\documentclass[11pt,reqno]{amsart}

\usepackage{amsmath,amssymb,amsfonts,amsthm,mathtools}
\usepackage[margin=1.2in]{geometry}
\usepackage{hyperref}
\usepackage[nameinlink,capitalize]{cleveref}
\usepackage{microtype}

\numberwithin{equation}{section}
\allowdisplaybreaks[1]
\hypersetup{
  pdftitle={Eventual smoothness of weak inverse mean curvature flow in hyperbolic space},
  pdfauthor={Chaoqun Gao, Tianci Luo, Yong Wei and Rong Zhou},
  colorlinks=true,
  linkcolor=blue,
  citecolor=magenta,
  urlcolor=blue,
}

\newtheorem{theorem}{Theorem}[section]
\newtheorem{proposition}[theorem]{Proposition}
\newtheorem{lemma}[theorem]{Lemma}

\theoremstyle{remark}
\newtheorem{remark}[theorem]{Remark}

\title[Eventual smoothness of weak IMCF in hyperbolic space]{Eventual smoothness of weak inverse mean\\ curvature flow in hyperbolic space}

\author{Chaoqun Gao}
\author{Tianci Luo}
\author{Yong Wei}
\author{Rong Zhou}

\address{School of Mathematical Sciences, University of Science and Technology of China, Hefei 230026, P. R. China}

\email{gaochaoqun@mail.ustc.edu.cn}
\email{Luo\_tianci@mail.ustc.edu.cn}
\email{yongwei@ustc.edu.cn}
\email{zhourong@mail.ustc.edu.cn}

\date{\today}

\begin{document}

\begin{abstract}
We prove that the weak inverse mean curvature flow starting from a smooth bounded domain $\Omega$ with connected exterior in hyperbolic space $\mathbb H^n$, $n\geq3$, becomes smooth and strictly mean convex in finite time. In fact, if the evolving hypersurface is a Lipschitz radial graph at some positive time, then it is of class $C^{1,\beta}$ for some $\beta\in(0,1)$ and the flow continues smoothly from this hypersurface without a jump. As applications we prove two sharp weighted Minkowski inequalities and a sharp unweighted Minkowski inequality. These give lower bounds for integrals of the positive part of the mean curvature over $\partial\Omega$ in terms of the strictly minimizing hull of $\Omega$. To prove the inequalities we use elliptic regularization to derive sharp growth estimates for the weighted and unweighted total mean curvatures along the weak flow, including across jumps. A weighted Heintze-Karcher inequality with a remainder depending on the inradius plays a crucial role in the characterization of equality.
\end{abstract}

\maketitle

\section{Introduction}\label{sec:introduction}

In this paper we study the regularity of the weak inverse mean curvature flow in hyperbolic space and give some applications to geometric inequalities. Recall that a smooth family of hypersurfaces evolves by inverse mean curvature flow (IMCF) if its position vector $X$ satisfies
\begin{equation}\label{eq:classical-IMCF-introduction}
\frac{\partial X}{\partial t}=\frac{1}{H}\nu,
\end{equation}
where $\nu$ is the outward unit normal and $H>0$ is the mean curvature.

For smooth closed star-shaped and mean convex hypersurfaces in Euclidean space, Gerhardt~\cite{Gerhardt1990} and Urbas~\cite{Urbas1990} proved independently that the flow \eqref{eq:classical-IMCF-introduction} exists for all time and converges after rescaling to a round sphere. Under the same assumptions, Gerhardt~\cite{Gerhardt2011} proved long time existence and asymptotically umbilical of the flow \eqref{eq:classical-IMCF-introduction} in hyperbolic space $\mathbb H^n$. The asymptotic behavior in this case is more delicate. In fact, Hung and Wang~\cite{HungWang2015} constructed examples in $\mathbb H^3$ for which the rescaled induced metrics do not converge to a round metric. See also Neves~\cite{Neves2010} on the difficulties which arise in applying the flow in asymptotically hyperbolic manifolds.

In applications to geometric inequalities and general relativity one would like to allow initial hypersurfaces on which the mean curvature may vanish or change sign. In this case even short time existence of a smooth solution may fail. In their proof of the Riemannian Penrose inequality, Huisken and Ilmanen~\cite{HuiskenIlmanen2001} introduced a variational notion of weak solution in which the evolving regions are sublevel sets of a locally Lipschitz function. This formulation allows the flow to jump across an open region on which the function is constant. The relation between weak IMCF and $p$-harmonic functions was studied later by Moser~\cite{Moser2007} and Kotschwar-Ni~\cite{KotschwarNi2009}. More recently, Benatti, Pluda and Pozzetta~\cite{BenattiPludaPozzetta2024} used nonlinear potentials to derive monotonicity formulas along the weak flow.

\subsection{Eventual smoothness of weak IMCF in \texorpdfstring{$\mathbb H^n$}{Hn}}

A natural question is whether the weak flow becomes smooth after a finite time. In Euclidean space this was proved by Huisken and Ilmanen~\cite{HuiskenIlmanen2008}. An important ingredient in their proof is that one can start a smooth flow from a star-shaped $C^1$ hypersurface with bounded nonnegative weak mean curvature. Li and the third author~\cite{LiWei2017} obtained a similar result in Kottler spaces of nonnegative mass, which include hyperbolic space as the special case of zero mass.

In hyperbolic space Harvie~\cite[Theorem~1.1]{Harvie2026} used the Aleksandrov reflection principle to show that the weak levels are Lipschitz radial graphs after an explicit time $T_H$. This estimate holds in all dimensions. For $3\leq n\leq7$ the regularity theory of Huisken and Ilmanen gives $C^{1,\beta}$ regularity of the levels, and Harvie was able to apply the result of Li and the third author \cite{LiWei2017} to prove smoothness for $t>T_H$. In higher dimensions the same regularity theory allows for a singular set. We show that once a level is a Lipschitz radial graph, the weak mean curvature equation for the graph suffices to rule out such singularities.

To state our first result, let $r=d_{\mathbb H}(o,\cdot)$ denote the distance from a point $o\in\mathbb H^n$. In geodesic polar coordinates, the hyperbolic metric is $\bar g=dr^2+\sinh^2r\,\sigma$, where $\sigma$ is the round metric on $\mathbb S^{n-1}$. For a proper weak solution $u$ starting from a bounded domain $\Omega$, we write
\begin{equation*}
E_t=\{u<t\},\qquad E_t^+=\operatorname{int}\{u\leq t\}.
\end{equation*}
We denote the evolving hypersurface $\partial E_t$ by $\Sigma_t$.

\begin{theorem}\label{thm:main-eventual-smoothness}
Let $\Omega\Subset\mathbb H^n$, $n\geq3$, be a smooth bounded domain whose exterior is connected. Let $u$ be its proper weak inverse mean curvature flow. Fix $o\in\Omega$, write $r=d_{\mathbb H}(o,\cdot)$, and set
\begin{equation}\label{eq:explicit-smoothing-time}
r_-=\min_{\partial\Omega}r,\qquad
r_+=\max_{\partial\Omega}r,\qquad
T_H=(n-1)\log\frac{\sinh r_+}{\sinh r_-}.
\end{equation}
Then the hypersurfaces $\Sigma_t$, $t>T_H$, form a smooth solution of \eqref{eq:classical-IMCF-introduction}. They are strictly mean convex and strictly star-shaped with respect to $o$. Moreover,
\begin{equation}\label{eq:main-angle-limit}
\inf_{\Sigma_t}\langle\nu,\partial_r\rangle
\longrightarrow 1
\qquad\text{as}\ t\longrightarrow\infty.
\end{equation}
\end{theorem}

This extends Harvie's regularity theorem to all dimensions.  The waiting time $T_H$ in \eqref{eq:explicit-smoothing-time} is precisely the time it takes the geodesic sphere of radius $r_-$ centered at $o$ to expand to the sphere of radius $r_+$ under IMCF. The estimate~\eqref{eq:quantitative-radial-angle} below gives the rate of convergence in~\eqref{eq:main-angle-limit}.

The role of $T_H$ in the proof is to ensure that the weak levels are Lipschitz radial graphs for $t>T_H$. In fact, we prove in~\cref{prop:radial-continuation} that if $\Sigma_s$ is such a graph at any time $s>0$, then $\Sigma_s$ is of class $C^{1,\beta}$ for some $\beta\in(0,1)$ and the flow continues smoothly for $t>s$ without a jump at $s$. For a wider class of inverse curvature flows, Bourni, Espinar and Mishra \cite[Remark~3.12]{BourniEspinarMishra2026} asked whether smoothness follows once the evolving hypersurface becomes star-shaped. Our result addresses this question for variational weak IMCF in $\mathbb H^n$. For related results in asymptotically flat and three-dimensional asymptotically hyperbolic manifolds, we refer to \cite{HarvieWang2024,HarvieWang2026ALH,ShiZhu2021}.

\subsection{Minkowski inequalities}

One application of~\cref{thm:main-eventual-smoothness} is to extend several sharp geometric inequalities in hyperbolic space which were first proved for star-shaped mean-convex hypersurfaces. For such hypersurfaces, Brendle, Hung and Wang~\cite{BrendleHungWang2016} and de Lima and Gir\~ao~\cite{deLimaGirao2016} proved two weighted Minkowski inequalities. An unweighted inequality was obtained by Brendle, Guan and Li~\cite{BGL} (see also~\cite[Theorem~4.2]{GL21}). We refer to Hu, Li and the third author~\cite{HuLiWei2022} for related inequalities proved using locally constrained curvature flows.

The use of weak IMCF to remove the assumption of star-shapedness goes back to the work of Huisken~\cite{Huisken2009} on the classical Minkowski inequality for smooth outward minimizing domains in Euclidean space. See also Guan and Li \cite[Theorem~6]{GuanLi2009} for the statement and Freire and Schwartz \cite{FreireSchwartz2014} for a proof when the boundary is strictly mean convex. For a general smooth bounded domain $\Omega$ in $\mathbb R^n$, Agostiniani, Fogagnolo and Mazzieri~\cite{AgostinianiFogagnoloMazzieri2022} used nonlinear potential theory to prove a lower bound for $\int_{\partial\Omega}|H|\,d\mu$ in terms of the perimeter of the strictly minimizing hull of $\Omega$.

In Schwarzschild space the third author~\cite{Wei2018} applied weak IMCF to prove a weighted Minkowski inequality for outward minimizing domains. In hyperbolic space Harvie~\cite[Theorem~1.2]{Harvie2026} used his regularity result to extend the two weighted inequalities to smooth bounded domains with connected boundary in dimensions $3\leq n\leq7$. As in the Euclidean case, the lower bounds for the weighted integral of $|H|$ involve the strictly minimizing hull. In the same range of dimensions Pan and Yang~\cite{PanYang2025} proved the unweighted inequality for smooth outward minimizing domains.

We extend all three inequalities to smooth bounded domains with connected exterior in every dimension $n\geq3$. In each case it suffices to integrate the positive part $H_+=\max\{H,0\}$ of the mean curvature over the boundary. Let $\Omega^+$ denote the strictly minimizing hull of $\Omega$ and let $\omega_{n-1}=|\mathbb S^{n-1}|$. For $p\in\mathbb H^n$, set $f_p(x)=\cosh d_{\mathbb H}(p,x)$.

\begin{theorem}\label{thm:main-hyperbolic-Minkowski}
Let $\Omega\Subset\mathbb H^n$, $n\geq3$, be a smooth bounded domain whose exterior is connected. For every $p\in\mathbb H^n$, there hold
\begin{equation}\label{eq:main-hyperbolic-Minkowski}
\frac{1}{(n-1)\omega_{n-1}}
\int_{\partial\Omega}f_p H_+\,d\mu
\geq
\left(\frac{|\partial\Omega^+|}{\omega_{n-1}}\right)^{
\frac{n-2}{n-1}}
+\frac{n}{\omega_{n-1}}\int_{\Omega^+}f_p\,dV
\end{equation}
and
\begin{equation}\label{eq:main-hyperbolic-pure-area}
\frac{1}{(n-1)\omega_{n-1}}
\int_{\partial\Omega}f_p H_+\,d\mu
\geq
\left(\frac{|\partial\Omega^+|}{\omega_{n-1}}\right)^{
\frac{n-2}{n-1}}
+\left(\frac{|\partial\Omega^+|}{\omega_{n-1}}\right)^{
\frac{n}{n-1}}.
\end{equation}
Equality in either inequality holds if and only if
$\partial\Omega$ is a geodesic sphere centered at $p$.
\end{theorem}

Denote by $B_R$ a geodesic ball of radius $R$. For the unweighted inequality, we define $\xi:(0,\infty)\to(0,\infty)$ by
\begin{equation}\label{eq:unweighted-sphere-profile}
\xi\left(|\partial B_R|\right)
=\int_{\partial B_R}H\,d\mu
-(n-1)\operatorname{Vol}(B_R),\qquad R>0.
\end{equation}

\begin{theorem}\label{thm:main-unweighted-Minkowski}
Let $\Omega\Subset\mathbb H^n$, $n\geq3$, be a smooth bounded domain whose exterior is connected. Then
\begin{equation}\label{eq:main-unweighted-Minkowski}
 \int_{\partial\Omega}H_+\,d\mu-(n-1)\operatorname{Vol}(\Omega^+)
 \geq\xi\bigl(|\partial\Omega^+|\bigr).
\end{equation}
Equality holds if and only if $\partial\Omega$ is a geodesic sphere.
\end{theorem}

\begin{remark}\label[remark]{rem:outward-minimizing}
Assume $\Omega\Subset\mathbb H^n$ is a smooth bounded outward minimizing domain. Its exterior is connected, since filling any bounded component
would decrease the perimeter. The mean curvature of $\partial\Omega$ is nonnegative, and by \eqref{eq:preliminary-hull-area-law},
$|\partial\Omega^+|=|\partial\Omega|$. Since $\Omega\subset\Omega^+$
and $f_p>0$, replacing $\Omega^+$ by $\Omega$ in the volume terms
can only weaken \eqref{eq:main-hyperbolic-Minkowski} and
\eqref{eq:main-unweighted-Minkowski}. Thus
\eqref{eq:main-hyperbolic-Minkowski}, \eqref{eq:main-hyperbolic-pure-area}
and \eqref{eq:main-unweighted-Minkowski} imply the classical Minkowski
inequalities with the same equality cases.

The assumption that the exterior of $\Omega$ is connected is essential for the characterization of equality. To see this, consider the annulus $\Omega=B_R(p)\setminus\overline{B_r(p)}$ with $0<r<R$. Since $B_R(p)$ is a strictly minimizing hull, $\Omega^+\subset B_R(p)$. The two sets agree near $\partial B_R(p)$, so $|\partial\Omega^+|\geq|\partial B_R(p)|$. The strict minimizing property of $\Omega^+$ then gives $\Omega^+=B_R(p)$. Since $H=-(n-1)\coth r$ on the inner boundary, only the outer sphere contributes to the integrals of $H_+$. Thus all three inequalities hold with equality, although $\Omega$ is not a ball.
\end{remark}

\subsection{Outline of the proofs}

In view of Harvie's estimate, the main point in proving~\cref{thm:main-eventual-smoothness} is to improve the regularity of a Lipschitz radial graph $\Sigma_s$. For this we need a bound for its weak mean curvature, whereas the identity $H=|\bar\nabla u|$ is known a priori only for almost every time. In~\cref{sec:weak-estimates} we use the exponential area law and the nestedness of the evolving regions to obtain strict convergence in $BV$ from either side. Passing to the limit in the first variation then gives the required bound at every positive time, even at a jump.

On a Lipschitz radial graph the first variation formula gives a uniformly elliptic equation in divergence form with bounded right-hand side. In~\cref{sec:eventual-smoothness} we take difference quotients along rotations of the sphere to obtain $C^{1,\beta}$ regularity of the graph. We can then start a smooth flow from $\Sigma_s$ by the result of Li and the third author~\cite[Theorem~1.2]{LiWei2017}. A comparison argument shows that the two flows agree for $t>s$ and that there is no jump at $s$.

To prove the Minkowski inequalities we would like to compare the total mean curvature of the smooth hypersurfaces at large times with that of the initial hypersurface. The difficulty is that the intervening levels may have singularities and the flow may jump. Even at the initial time there may be a jump, since the regions $E_t$ approach $\Omega^+$ as $t$ decreases to zero. The weak mean curvature of $\partial\Omega^+$ is nonnegative and vanishes away from $\partial\Omega$. On the contact set it agrees almost everywhere with the mean curvature of $\partial\Omega$. Thus in estimating the total mean curvature of $\partial\Omega^+$ from above we need only the positive part of $H$ on $\partial\Omega$.

For the weighted inequalities we need a lower bound for the growth rate of the weighted volume. In~\cref{sec:singular-HK} we use the projected normal map of F.~Li~\cite{Li2026HK} on the $C^2$ pieces given by Menne's second-order rectifiability theorem~\cite{Menne2013}. To show that their images cover almost all of the projected region, we construct interior touching balls and use the normal bundle estimate of Maggi and Santilli~\cite{MaggiSantilli2025} to exclude contacts with the exceptional set. Keeping track of the radii of these balls gives a remainder in the weighted Heintze-Karcher inequality depending on the inradius.

In~\cref{sec:Minkowski} we estimate the growth of the total mean curvature, both with and without the weight $f_p$, by a divergence calculation on the elliptic regularizations. Although we work in the ambient space of dimension $n$, completing a square gives the sharp coefficient $1/(n-1)$ up to terms which tend to zero after integration. To pass to the limit in the quadratic terms we use the first variation formula to prove strong local $L^2$ convergence of the gradients.

For any fixed $p\in\mathbb H^n$ the levels are eventually smooth, strictly mean convex and star-shaped with respect to $p$. We can therefore apply the inequalities of Brendle, Hung and Wang~\cite{BrendleHungWang2016} and de Lima and Gir\~ao~\cite{deLimaGirao2016} to these levels. Combining the surface and volume estimates, we obtain monotonicity formulas which carry the resulting lower bounds back to $\partial\Omega^+$. Equality in either inequality of~\cref{thm:main-hyperbolic-Minkowski} forces the Heintze-Karcher remainder to vanish on almost every level. It follows that the weak mean curvature is bounded below by that of the sphere of the same area. Using the divergence theorem we then show that the distance to $p$ is constant on each such level.

In the unweighted case we subtract $n-1$ times the enclosed volume from the total mean curvature. The volume derivative then cancels, including its contribution at jumps. In~\cref{sec:unweighted-Minkowski} we combine the resulting monotonicity formula with the angle estimate~\eqref{eq:quantitative-radial-angle} to prove~\cref{thm:main-unweighted-Minkowski}. The isoperimetric deficit in this formula also gives the characterization of equality.

\section{Weak levels and their first variation}\label{sec:weak-estimates}

We begin by recalling the variational formulation of weak IMCF due to Huisken and Ilmanen~\cite{HuiskenIlmanen2001}. We shall be particularly interested in the behavior of the mean curvature integrals as we approach a jump time. Although the two hypersurfaces on either side of a jump may be quite different, they have the same area at any positive time. We use this fact to obtain the first variation formula on both hypersurfaces and to identify the one-sided limits of the integrals.

We write $m=n-1$ for the dimension of the hypersurfaces. A domain is a connected open set. We denote by $\bar\nabla$, $\bar\Delta$ and $\operatorname{div}$ the covariant derivative, Laplacian and divergence in $\mathbb H^n$, and by $dV$ and $d\mu$ the volume and hypersurface measures, respectively. We choose the sign of the second fundamental form so that $h(X,Y)=\langle\bar\nabla_X\nu,Y\rangle$ for the outward unit normal $\nu$. With this convention the mean curvature $H=\operatorname{tr}h$ of a geodesic sphere of radius $R$ is $m\coth R$.

For a locally finite perimeter set $E$, we denote by $\mu_E$ its perimeter measure and by $P(E,W)$ its perimeter in $W$, so that
\begin{equation*}
 \mu_E=|D\chi_E|=\mathcal H^m_{\bar g}\llcorner\partial^*E,
 \qquad P(E,W)=\mu_E(W).
\end{equation*}
We write $P(E)$ for the total perimeter. When
$\mathcal H^m_{\bar g}(\partial E\setminus\partial^*E)=0$ we also denote $|\partial E|=P(E)$.  
The varifold $\mathbf V_E=\mathbf v(\partial^*E,1)$ associated with $E$ has unit density. Under the sign convention above, the mean curvature vector of $\mathbf V_E$, when it exists, is $-H_E\nu_E$. For a function $F$ of locally bounded variation in time we denote its distributional derivative by $dF$.

\subsection{Weak solutions and minimizing hulls}\label{subsec:weak-formulation}

If a region is foliated by a smooth solution of
\eqref{eq:classical-IMCF-introduction} and $u=t$ on the hypersurface at time $t$, then $\bar\nabla u/|\bar\nabla u|$ is the outward unit normal and $|\bar\nabla u|$ is the mean curvature of the hypersurface. Thus $u$ satisfies the equation
\begin{equation}\label{eq:weak-level-set-equation}
 \operatorname{div}\!\left(\frac{\bar\nabla u}{|\bar\nabla u|}\right)
 =|\bar\nabla u|
\end{equation}
in this region. To allow for jumps of the flow, Huisken and Ilmanen \cite{HuiskenIlmanen2001} gave the following variational formulation of \eqref{eq:weak-level-set-equation}. A locally Lipschitz function $u$ on an open set $W$ is a weak solution if
\begin{equation}\label{eq:weak-function-minimization}
 J_u(u,K)\leq J_u(v,K),\qquad
 J_u(v,K)=\int_K\bigl(|\bar\nabla v|+v|\bar\nabla u|\bigr)\,dV,
\end{equation}
for every $v\in\operatorname{Lip}_{\mathrm{loc}}(W)$ and every
compact set $K\Subset W$ containing $\{v\ne u\}$. Equivalently,
by \cite[Lemma~1.1]{HuiskenIlmanen2001}, each sublevel set
$E_t=\{u<t\}$ satisfies
\begin{equation}\label{eq:weak-set-minimization}
 J_u(E_t,K)\leq J_u(F,K),\qquad
 J_u(F,K)=P(F,K)-\int_{F\cap K}|\bar\nabla u|\,dV,
\end{equation}
for every set $F$ of locally finite perimeter with
$F\mathbin\triangle E_t\subset K\Subset W$. By
\cite[(1.9)]{HuiskenIlmanen2001}, \eqref{eq:weak-set-minimization}
also holds with $E_t$ replaced by $\{u\leq t\}$.

We say that $u\in\operatorname{Lip}_{\mathrm{loc}}(\mathbb H^n)$ defines a weak flow starting from a bounded open set $\Omega$ if $\{u<0\}=\Omega$ and $u$ solves \eqref{eq:weak-level-set-equation} weakly in $\mathbb H^n\setminus\overline\Omega$. For $t>0$, \eqref{eq:weak-set-minimization} holds for every
competitor $F\supset\Omega$ for which $F\mathbin\triangle E_t$
has compact closure, even if the variation meets $\partial\Omega$.
For $\{u\leq t\}$ the same assertion holds for $t\geq0$
\cite[Lemma~1.2 and (1.9)]{HuiskenIlmanen2001}.
We call the solution
proper if $u(x)\to\infty$ as $x\to\infty$. At a jump time the two open sets $E_t=\{u<t\}$ and $E_t^+=\operatorname{int}\{u\leq t\}$
describe the regions just before and just after the jump.

To describe the relation between these two sets, recall that a set $E$ is outward minimizing if $P(E,K)\leq P(F,K)$ whenever $F\supset E$ and $F\setminus E$ is contained in a compact set $K$. If equality can hold only when $F=E$ almost everywhere, we call $E$ a strictly minimizing hull. For an outward minimizing set we choose the open representative consisting of its points of density one
\cite[p.~371]{HuiskenIlmanen2001}. The strictly minimizing hull $\Omega^+$ of $\Omega$ is obtained by taking the intersection, modulo null sets, of all strictly minimizing hulls containing $\Omega$ and passing to this representative.

For a proper weak flow, $E_t$ is outward minimizing for $t>0$ and $E_t^+$ is a strictly minimizing hull for $t\geq0$. Moreover, we have
\begin{equation}\label{eq:preliminary-hull-area-law}
 E_0^+=\Omega^+,\qquad
 P(E_t)=P(E_t^+)=e^t P(\Omega^+)\quad(t>0)
\end{equation}
by the minimizing hull property and the exponential growth lemma \cite[1.4 and 1.6]{HuiskenIlmanen2001}. In particular, a jump at a positive time leaves the area unchanged. At the initial time we have $P(\Omega^+)=P(\Omega)$ if and only if $\Omega$ is outward minimizing.

For the comparison of weak and smooth flows in
\cref{sec:eventual-smoothness} we recall the following two results of Huisken and Ilmanen.

\begin{lemma}[{\cite[Theorem~2.2]{HuiskenIlmanen2001}}]
\label[lemma]{lem:weak-comparison}
Let $M$ be a smooth Riemannian manifold without compact components. If $u$ and $v$ are weak solutions in an open set $W\subset M$ and $\{v>u\}\Subset W$, then $v\leq u$ in $W$. If two weak flows satisfy $E_0\subset F_0$, then
$E_t\subset F_t$ as long as $E_t$ is precompact. In particular, the initial set determines all levels at positive times of a weak flow with precompact levels.
\end{lemma}

\begin{lemma}[{\cite[Lemmas~1.1 and~2.3]{HuiskenIlmanen2001}}]
\label[lemma]{lem:smooth-flow-weak}
Let $\{\partial F_s\}_{c\leq s<d}$ be a smooth inverse mean
curvature flow with $H>0$. The arrival function $v=s$ on
$\partial F_s$ is a weak solution in the region
$\bigl(\bigcup_{c\leq s<d}F_s\bigr)\setminus\overline{F_c}$
foliated by the flow.
\end{lemma}

\subsection{Existence and radial bounds}\label{subsec:existence-radial}

In hyperbolic space, the expanding geodesic spheres provide both the barrier needed for the existence of a proper solution and bounds on the position of the evolving hypersurfaces.

\begin{proposition}\label[proposition]{prop:weak-existence}
Let $\Omega\Subset\mathbb H^n$ be a smooth bounded domain. There exists a proper weak solution $u$ starting from $\Omega$, and it is unique on $\mathbb H^n\setminus\Omega$. If $B_{R_-}(o)\subset\Omega\subset B_{R_+}(o)$, then
\begin{equation}\label{eq:weak-spherical-trapping}
 B_{R_-(t)}(o)\subset E_t\subset B_{R_+(t)}(o),
 \qquad \sinh R_\pm(t)=e^{t/m}\sinh R_\pm,\quad t>0.
\end{equation}
\end{proposition}

\begin{proof}
Under inverse mean curvature flow a geodesic sphere remains a geodesic sphere and its radius satisfies $R'(t)=\tanh R(t)/m$. Integrating with $R(0)=R$, we obtain the arrival time at distance $r$ from the center,
\begin{equation}\label{eq:spherical-arrival}
 \psi_R(r)=m\log\frac{\sinh r}{\sinh R}.
\end{equation}
In particular, $\psi_R$ is a smooth solution of
\eqref{eq:weak-level-set-equation} outside $B_R(o)$ and tends to infinity as $r\to\infty$. Extending $\psi_R$ to a locally Lipschitz function which is negative inside the ball, we obtain a proper weak flow from $B_R(o)$ by \cref{lem:smooth-flow-weak} and \cite[Lemma~1.2]{HuiskenIlmanen2001}. We therefore have a proper
subsolution with precompact initial set, so the existence and uniqueness assertion follows from
\cite[Theorem~3.1]{HuiskenIlmanen2001}. Comparing the flow from $\Omega$ with the flows from $B_{R_-}(o)$ and $B_{R_+}(o)$ by \cref{lem:weak-comparison}, we obtain
\eqref{eq:weak-spherical-trapping}.
\end{proof}

The comparison with spheres controls the position of the weak levels. To estimate their mean curvature we shall use the following consequence of the local gradient estimate of Huisken and Ilmanen~\cite[Theorem~3.1]{HuiskenIlmanen2001}.

\begin{proposition}\label[proposition]{prop:weak-uniform-slope}
The solution in \cref{prop:weak-existence} satisfies
\begin{equation}\label{eq:weak-gradient-bound}
 |\bar\nabla u|\leq\Lambda
 \quad\text{a.e. on }\mathbb H^n\setminus\overline\Omega,
\end{equation}
where $\Lambda$ depends only on $n$ and
$\|(H_{\partial\Omega})_+\|_{L^\infty(\partial\Omega)}$.
\end{proposition}

\begin{proof}
On the hyperbolic space $\mathbb H^n$, the geometric radius in \cite[Definition~3.3]{HuiskenIlmanen2001} is bounded below by a positive constant $\sigma_n$ depending only on $n$. By \cite[Theorem~3.1, (3.1)]{HuiskenIlmanen2001}, we may take
$\Lambda=\|(H_{\partial\Omega})_+\|_{L^\infty(\partial\Omega)}
+C(n)/\sigma_n$.
\end{proof}

\subsection{Density estimates for the weak levels}\label{subsec:gradient-bound}

We denote the perimeter measures of $E_t$ and $E_t^+$ by $\mu_t$ and $\mu_t^+$, respectively. In the proof of~\cref{prop:singular-weighted-HK} we shall use balls which touch the topological boundary of a weak level from the inside, whereas the first variation formula involves only the reduced boundary. We therefore need to know that the topological boundary agrees with the support of the perimeter measure and differs from the reduced boundary by a set of measure zero. This is a consequence of the density estimates below.

\begin{lemma}\label[lemma]{lem:weak-level-local-geometry}
Let $u$ be as in \cref{prop:weak-existence} and fix $0<a\leq b<\infty$.
For $a\leq t\leq b$, the boundaries of $E_t$ and $E_t^+$ lie in
a fixed compact subset of $\mathbb H^n\setminus\overline\Omega$.
There exist positive constants $c,C$ and $\rho_0$ depending only on
$n,\Lambda,a,b$ and $\Omega$ such that, for $E=E_t$ or $E_t^+$,
$x\in\partial E$ and $0<\rho<\rho_0$, we have
\begin{equation}\label{eq:pointed-phase-density}
 \min\{|E\cap B_\rho(x)|,\,|B_\rho(x)\setminus E|\}\geq c\rho^n,
 \qquad c\rho^m\leq P(E,B_\rho(x))\leq C\rho^m.
\end{equation}
In particular, for each $t>0$ and $E=E_t$ or $E_t^+$,
\begin{equation}\label{eq:boundary-equals-support}
 \partial E=\operatorname{spt}\mu_E,\qquad
 \mathcal H^m_{\bar g}(\partial E\setminus\partial^*E)=0.
\end{equation}
Moreover,
\begin{equation}\label{equ-uleqt}
 |\{u\leq t\}\setminus E_t^+|=0\qquad(t\geq0).
\end{equation}
If $t>0$ and $|E_t^+\setminus E_t|=0$, then $E_t=E_t^+$.
\end{lemma}

\begin{proof}
Since $u$ is continuous and $u(x)\to\infty$ as $x\to\infty$,
\begin{equation*}
 \partial E_t\cup\partial E_t^+\subset\{u=t\}
 \subset\{a\leq u\leq b\}\Subset\mathbb H^n\setminus\overline\Omega
 \qquad(a\leq t\leq b).
\end{equation*}
Put $F_s=\{u\leq s\}$. For $s>0$ and $E\in\{E_s,F_s\}$,
it follows from \eqref{eq:weak-set-minimization} and
\eqref{eq:weak-gradient-bound} that
\begin{equation}\label{eq:weak-perimeter-comparison}
 P(E,W)\leq P(F,W)+\Lambda|E\mathbin\triangle F|
\end{equation}
for any set $F$ of locally finite perimeter with $E\mathbin\triangle F\Subset W\Subset
\mathbb H^n\setminus\overline\Omega$. In local coordinates the
perimeter integrand is
$\sqrt{\det\bar g}\,(\bar g^{ij}\xi_i\xi_j)^{1/2}$. Applying the
density estimates of De Philippis and Maggi
\cite[Lemma~2.8]{DePhilippisMaggi2015} to
\eqref{eq:weak-perimeter-comparison}, we obtain
\eqref{eq:pointed-phase-density} at points of
$\operatorname{spt}\mu_E$. The constants are independent of $s$ on any
compact subset of $\mathbb H^n\setminus\overline\Omega$.

So far the estimates hold on the support of the perimeter measure. To obtain them at an arbitrary boundary point at time $t$, we first apply them to nearby levels. Fix $a\leq t\leq b$ and take $\rho_0$ sufficiently small that
\eqref{eq:pointed-phase-density} applies at all points of
$\operatorname{spt}\mu_s$ within distance $\rho_0$ of $\{a\leq u\leq b\}$.
Let $0<\rho<\rho_0$.
If $x\in\partial E_t$, choose $y\in B_{\rho/2}(x)$ with $u(y)<t$
and take $\max\{0,u(y)\}<s<t$. If $x\in\partial F_t$, choose
$y\in B_{\rho/2}(x)$ with $u(y)>t$ and take $t<s<u(y)$.
In either case $u(x)=t$ and both open sets $\{u<s\}$ and $\{u>s\}$
meet $B_{\rho/2}(x)$. By the relative isoperimetric inequality
there exists $x_s\in B_{\rho/2}(x)\cap\operatorname{spt}\mu_s$.
Applying \eqref{eq:pointed-phase-density} in
$B_{\rho/2}(x_s)\subset B_\rho(x)$ gives
\begin{equation*}
 \min\{|E_s\cap B_\rho(x)|,\,|B_\rho(x)\setminus E_s|\}
 \geq c(\rho/2)^n.
\end{equation*}
As $s\uparrow t$ we have $E_s\uparrow E_t$, and as $s\downarrow t$
we have $E_s\downarrow F_t$. Thus the volume bound in
\eqref{eq:pointed-phase-density} holds on $\partial E_t$ and
$\partial F_t$.

In particular, $\partial F_t$ contains no point of density one
of $F_t$. For $t=0$ the argument with $s\downarrow0$ applies
at points of $\partial F_0\setminus\overline\Omega$. Since $\Omega\subset
\operatorname{int}F_0$ and $\operatorname{Vol}(\partial\Omega)=0$,
\eqref{equ-uleqt} follows from the density theorem.

For $t>0$, we have $\partial E_t^+\subset\partial F_t$ and
$\mu_t^+=\mu_{F_t}$ by \eqref{equ-uleqt}. Thus for $E\in\{E_t,E_t^+\}$
both $E$ and its complement have positive volume in each ball centered on $\partial E$. By the relative isoperimetric
inequality, $\partial E\subset\operatorname{spt}\mu_E$. The reverse
inclusion is immediate. This proves \eqref{eq:pointed-phase-density}
on $\partial E$.

Let $Z=\partial E\setminus\partial^*E$ and let $W$ be an open set
containing $Z$. For any $0<\delta<\rho_0$, the $5r$ covering lemma
gives disjoint balls $B_{\rho_i}(x_i)\subset W$ with $x_i\in Z$ and
$\rho_i<\delta$ such that $Z\subset\bigcup_i B_{5\rho_i}(x_i)$.
By \eqref{eq:pointed-phase-density},
\begin{equation*}
 \sum_i\rho_i^m\leq c^{-1}\sum_i\mu_E(B_{\rho_i}(x_i))
 \leq c^{-1}\mu_E(W).
\end{equation*}
Since $\mu_E(Z)=0$, we can make $\mu_E(W)$ arbitrarily small.
It follows that $\mathcal H^m_{\bar g}(Z)=0$, which proves
\eqref{eq:boundary-equals-support}.

Finally, if $t>0$ and $|E_t^+\setminus E_t|=0$, then $\mu_t=\mu_t^+$ and
hence $\partial E_t=\partial E_t^+$ by
\eqref{eq:boundary-equals-support}. Since $E_t$ is dense in
$E_t^+$, we conclude that $E_t=E_t^+$.
\end{proof}

\subsection{First variation and one-sided limits}

In passing to the limit in the first variation we need to control the unit normals as well as the perimeter measures. We first give a general observation which will also allow us to pass to the limit in the integrals of the scalar mean curvature.

Let $F_j$ and $F$ be sets of locally finite perimeter in
a Riemannian manifold $M$. We write $F_j\to F$ strictly in
$BV_{\rm loc}(M)$ if
\begin{equation}\label{eq:strict-bv-convergence}
 \chi_{F_j}\longrightarrow\chi_F\quad\text{in }L^1_{\rm loc}(M),
 \qquad \mu_{F_j}\rightharpoonup\mu_F,
\end{equation}
where the measures converge weakly against functions in $C_c(M)$.

\begin{lemma}\label[lemma]{lem:strict-bv-H}
Suppose $F_j\to F$ strictly in $BV_{\rm loc}(M)$. Write
$\mu_j,\mu$ for the perimeter measures and $\nu_j,\nu$ for the
outer unit normals of $F_j,F$, respectively. Suppose
\begin{equation}\label{eq:approximating-first-variation}
 \delta\mathbf V_{F_j}(Y)
 =\int_{\partial^*F_j} H_j\langle Y,\nu_j\rangle\,d\mu_j
 \qquad\text{for all }Y\in C_c^1(TM),
\end{equation}
where the $H_j$ are locally uniformly bounded. Then
$\delta\mathbf V_F=H_F\nu\mu$ for some
$H_F\in L^\infty_{\rm loc}(M,\mu)$. Local upper and lower bounds
on $H_j$ pass to $H_F$, and
\begin{equation}\label{eq:strict-bv-weighted-H}
 \lim_{j\to\infty}\int_{\partial^*F_j}\xi H_j\,d\mu_j
 =\int_{\partial^*F}\xi H_F\,d\mu
 \qquad\text{for all }\xi\in C_c(M).
\end{equation}
\end{lemma}

\begin{proof}
The first variation determines the mean curvature vector, while in~\eqref{eq:strict-bv-weighted-H} we need its scalar component with respect to the outer normal. It is therefore convenient to keep track of the normal by lifting the measures to the unit tangent bundle $SM$ of $M$. We set
\begin{equation*}
 \lambda_j=(\operatorname{id},\nu_j)_\#\mu_j,\qquad
 \gamma_j=(\operatorname{id},\nu_j)_\#(H_j\mu_j).
\end{equation*}
By the Gauss-Green formula and \eqref{eq:strict-bv-convergence},
$\nu_j\mu_j\rightharpoonup\nu\mu$ and
$\mu_j\rightharpoonup\mu$. Applying Reshetnyak's continuity theorem
\cite[Theorem~1.3]{Spector2011} in local orthonormal frames, we obtain
\begin{equation}\label{eq:normal-measure-convergence}
 \lambda_j\rightharpoonup\lambda=(\operatorname{id},\nu)_\#\mu.
\end{equation}
Here we multiply the vector measures by a nonnegative cutoff in
each coordinate neighborhood, so that their total variations
converge by \eqref{eq:strict-bv-convergence}.

By the local bounds on $H_j$, we may assume after passing
to a subsequence that $\gamma_j\rightharpoonup\gamma$.
If $c\leq H_j\leq C$ on an open set $W\subset M$ for all $j$,
then $c\lambda_j\leq\gamma_j\leq C\lambda_j$
on $SM|_W$. Thus $c\lambda\leq\gamma\leq C\lambda$ on $SM|_W$ by
\eqref{eq:normal-measure-convergence}. In particular $\gamma\ll\lambda$
and
\begin{equation*}
 \gamma=(\operatorname{id},\nu)_\#(H_F\mu),\qquad
 H_F(x)=\frac{d\gamma}{d\lambda}(x,\nu(x)),
\end{equation*}
where $c\leq H_F\leq C$ $\mu$-almost everywhere on $W$.

For $Y\in C_c^1(TM)$, we obtain from
\eqref{eq:normal-measure-convergence} and
\eqref{eq:approximating-first-variation}
\begin{align*}
 \delta\mathbf V_F(Y)
 &=\lim_{j\to\infty}\int_{SM}
   \bigl(\operatorname{div}_M Y-\langle\nabla_vY,v\rangle\bigr)
       \,d\lambda_j(x,v)\\
 &=\lim_{j\to\infty}\int_{SM}\langle Y,v\rangle\,d\gamma_j(x,v)
 =\int_{\partial^*F}H_F\langle Y,\nu\rangle\,d\mu.
\end{align*}
The first variation of $\mathbf V_F$ determines $H_F\nu\mu$ and
hence $H_F$ uniquely up to a set of $\mu$-measure zero. Thus the
whole sequence $\gamma_j$ converges to $\gamma$. Testing with
$(x,v)\mapsto\xi(x)$ gives \eqref{eq:strict-bv-weighted-H}.
\end{proof}

We now apply~\cref{lem:strict-bv-H} to the weak flow. As $s$ approaches $t>0$ from below or above, the limiting regions are $E_t$ and $E_t^+$, respectively, up to sets of measure zero. Since the areas agree by~\eqref{eq:preliminary-hull-area-law}, in either case we have precisely the convergence required in the lemma. At $t=0$ the same argument from the right gives the first variation on the boundary of the strictly minimizing hull.

\begin{lemma}\label[lemma]{lem:weighted-H-endpoints-all-dimensions}
Let $u$ be as in \cref{prop:weak-existence}. For $E=E_t$, $t>0$,
or $E=E_t^+$, $t\geq0$, we have
\begin{equation}\label{eq:weak-level-full-variation}
 \delta\mathbf V_E(Y)
 =\int_{\partial^*E}H_E\langle Y,\nu_E\rangle\,d\mu_E,
 \qquad 0\leq H_E\leq\Lambda\quad\mu_E\text{-a.e.}
\end{equation}
for all $Y\in C_c^1(T\mathbb H^n)$. Write $H(\cdot,t)=H_{E_t}$.
There is a set
$\mathcal T\subset(0,\infty)$ of full measure such that for
$t\in\mathcal T$,
\begin{equation}\label{eq:common-good-times}
 |\{u=t\}|=0,\qquad E_t=E_t^+,\qquad
 H(\cdot,t)=|\bar\nabla u|>0\quad\mu_t\text{-a.e.}
\end{equation}
For any continuous function $w$ on $\mathbb H^n$,
\begin{align}
 \lim_{s\uparrow t}\int_{\partial^*E_s}wH(\cdot,s)\,d\mu_s
 &=\int_{\partial^*E_t}wH(\cdot,t)\,d\mu_t
 &&(t>0),\label{eq:left-H-endpoint}\\
 \lim_{s\downarrow t}\int_{\partial^*E_s}wH(\cdot,s)\,d\mu_s
 &=\int_{\partial^*E_t^+}wH_{E_t^+}\,d\mu_t^+
 &&(t\geq0).\label{eq:right-H-endpoint}
\end{align}
On the initial hull $\Omega^+$ we have
\begin{equation}\label{eq:initial-hull-curvature-density}
 H_{\Omega^+}=
 \begin{cases}
 H_{\partial\Omega}&\text{on }\partial^*\Omega^+\cap\partial\Omega,\\
 0&\text{on }\partial^*\Omega^+\setminus\partial\Omega
 \end{cases}
 \qquad\mu_0^+\text{-a.e.}
\end{equation}
\end{lemma}

\begin{proof}
We first prove \eqref{eq:weak-level-full-variation} on $\partial^*E_t$
for almost every $t>0$, following Huisken and Ilmanen
\cite[(1.12)]{HuiskenIlmanen2001} (see also
\cite[Remark~4.2]{BenattiPludaPozzetta2024}). Put
$U=\{u>0\}$, $g=|\bar\nabla u|$ and $\nu=\bar\nabla u/g$ on
$\{g>0\}$, with $\nu=0$ on $\{g=0\}$. Let $\Phi_s$ be the flow of
$Y\in C_c^1(TU)$ and let $K\Subset U$ be a compact neighborhood of
its support. By \eqref{eq:weak-function-minimization},
$J_u(u\circ\Phi_{-s},K)$ has a minimum at $s=0$. Changing variables
in the gradient term and differentiating at $s=0$, we obtain
\begin{equation}\label{eq:inner-variation}
 \int_U g\bigl(\operatorname{div}Y-\langle\bar\nabla_\nu Y,\nu\rangle\bigr)\,dV
 =\int_U g\langle\bar\nabla u,Y\rangle\,dV.
\end{equation}

For $\zeta\in C_c^\infty((0,\infty))$ and
$Y\in C_c^1(T\mathbb H^n)$ we may use $\zeta(u)Y$ in
\eqref{eq:inner-variation} by approximation in $W^{1,1}$, in view of
\eqref{eq:weak-gradient-bound}. Since $\bar\nabla u=g\nu$, the
terms involving $\zeta'$ cancel. By the coarea formula,
$\nu=\nu_{E_t}$ and $0<g\leq\Lambda$ $\mu_t$-almost everywhere
for almost every $t>0$. Hence
\begin{equation}\label{eq:level-variation-integral}
 \int_0^\infty\zeta(t)\left\{\delta\mathbf V_{E_t}(Y)
 -\int_{\partial^*E_t}g\langle Y,\nu_{E_t}\rangle\,d\mu_t\right\}dt=0.
\end{equation}
Taking a countable dense family of test fields in
\eqref{eq:level-variation-integral}, we obtain
\eqref{eq:weak-level-full-variation} with $H(\cdot,t)=g$ for almost
every $t>0$. At most countably many sets $\{u=t\}$ have positive
volume. Thus \cref{lem:weak-level-local-geometry} gives
\eqref{eq:common-good-times} on a set $\mathcal T$ of full measure.

To extend the bound for the mean curvature from $\mathcal T$ to a prescribed time $t$, we claim that the following limits hold in the sense of~\eqref{eq:strict-bv-convergence}.
\begin{equation}\label{eq:weak-level-one-sided}
 E_s\longrightarrow E_t\quad\text{as }s\uparrow t\quad(t>0),
 \qquad
 E_s\longrightarrow E_t^+\quad\text{as }s\downarrow t\quad(t\geq0).
\end{equation}
The $L^1$ convergence follows from nestedness and \eqref{equ-uleqt}.
By lower semicontinuity any weak limit of $\mu_s$ dominates the
perimeter measure of the limiting set. By \eqref{eq:weak-spherical-trapping}
the measures are supported in a fixed compact set as $s\to t$.
By~\eqref{eq:preliminary-hull-area-law} their masses converge to the perimeter of the limiting set. Thus equality holds in the lower semicontinuity inequality, and the weak limit is the perimeter measure of this set.

Taking $s\in\mathcal T$ in \eqref{eq:weak-level-one-sided} and
applying \cref{lem:strict-bv-H}, we obtain
\eqref{eq:weak-level-full-variation} for $E_t$ at every $t>0$ and
for $E_t^+$ at every $t\geq0$. We can now take arbitrary sequences
in \eqref{eq:weak-level-one-sided}. Let $\chi$ be a cutoff
equal to one on the common compact set. Taking $\xi=\chi w$ in
\eqref{eq:strict-bv-weighted-H} gives \eqref{eq:left-H-endpoint}
and \eqref{eq:right-H-endpoint}.

By the obstacle regularity theorem of Huisken and Ilmanen
\cite[Theorem~1.3(iii) and the paragraph following (1.10)]{HuiskenIlmanen2001},
$\partial\Omega^+$ is of class $C^{1,1}$ away from a closed singular
set of dimension at most $n-8$, which is empty if $n\leq7$. In
particular, $|\partial\Omega^+|=P(\Omega^+)$. On the regular part
of $\partial\Omega^+$, \eqref{eq:initial-hull-curvature-density}
follows from the contact formula \cite[(1.15)]{HuiskenIlmanen2001}.
By \eqref{eq:weak-level-full-variation}, the first variation of
$\mathbf V_{\Omega^+}$ is absolutely continuous with respect to
$\mu_0^+$ and hence vanishes on the singular set.
\end{proof}

The limit from the right at zero involves the mean curvature of $\partial\Omega^+$. To return to the prescribed initial hypersurface we use the contact formula~\eqref{eq:initial-hull-curvature-density}. We also record a consequence of this formula which will be useful in discussing the equality cases.

\begin{lemma}\label[lemma]{lem:initial-hull-comparison}
Let $\Omega\Subset\mathbb H^n$ be a smooth bounded domain with
connected exterior. For every nonnegative continuous function $w$
on $\mathbb H^n$ we have
\begin{equation}\label{eq:Minkowski-contact-comparison}
 \int_{\partial^*\Omega^+}wH_{\Omega^+}\,d\mu_0^+
 \leq\int_{\partial\Omega}wH_+\,d\mu.
\end{equation}
If $\Omega^+$ agrees almost everywhere with a geodesic ball $B$,
then $\Omega=B$.
\end{lemma}

\begin{proof}
Put $C=\partial^*\Omega^+\cap\partial\Omega$. By
\eqref{eq:weak-level-full-variation} and
\eqref{eq:initial-hull-curvature-density}, $H_{\Omega^+}=H_+$ on
$C$ and $H_{\Omega^+}=0$ off $C$, up to a set of $\mu_0^+$-measure
zero. Since $\mu_0^+$ and $\mu$ agree on $C$, we have
\begin{equation*}
 \int_{\partial^*\Omega^+}wH_{\Omega^+}\,d\mu_0^+
 =\int_C wH_+\,d\mu\leq\int_{\partial\Omega}wH_+\,d\mu.
\end{equation*}

Suppose that $|\Omega^+\mathbin\triangle B|=0$. Then $\Omega^+=B$
since both sets consist of their points of density one.
As $H_{\partial B}>0$, \eqref{eq:initial-hull-curvature-density}
implies that the relatively open set
$\partial B\setminus\partial\Omega$ has zero area and hence is empty.
The exterior of $\Omega$ is connected, unbounded and disjoint from
$\partial B$. Thus $B\subset\overline\Omega$. By smoothness,
$B\subset\operatorname{int}\overline\Omega=\Omega\subset B$.
\end{proof}

\section{Smooth continuation from a Lipschitz radial graph}
\label{sec:eventual-smoothness}

By~\eqref{eq:weak-level-full-variation} the weak mean curvature of $\Sigma_s$ is bounded and nonnegative for every $s>0$. If $\Sigma_s$ were known to be of class $C^1$ and strictly star-shaped, we could therefore start a smooth flow from $\Sigma_s$ by the result of Li and the third author~\cite{LiWei2017}. We show that both of these properties follow as soon as $\Sigma_s$ is a Lipschitz radial graph.

\begin{proposition}\label[proposition]{prop:radial-continuation}
Let $u$ be as in \cref{prop:weak-existence}. Suppose that
$\Sigma_s$ is a Lipschitz radial graph with respect to $o\in E_s$
for some $s>0$. Then $\Sigma_s$ is of class $C^{1,\beta}$ for
some $\beta\in(0,1)$ and $E_s=E_s^+$. Moreover, the hypersurfaces
$\Sigma_t$, $t>s$, form a smooth solution of
\eqref{eq:classical-IMCF-introduction} and are strictly mean convex
and strictly star-shaped with respect to $o$.
\end{proposition}

\begin{proof}
Write $\Sigma_s$ as a graph $r=\rho(\theta)$ over $\mathbb S^m$
in geodesic polar coordinates about $o$. Set
\begin{equation*}
 w=\log\tanh\frac{\rho}{2},\qquad v=\sqrt{1+|Dw|_\sigma^2},
\end{equation*}
where $D$ is the covariant derivative with respect to $\sigma$.
Since $D\rho=\sinh\rho\,Dw$, we have
\begin{equation}\label{eq:radial-geometry}
 g_{ij}=\sinh^2\rho\,(\sigma_{ij}+D_iwD_jw),\qquad
 d\mu_s=\sinh^m\rho\,v\,d\sigma,\qquad
 \langle\nu,\partial_r\rangle=\frac1v.
\end{equation}
For $\psi\in C^\infty(\mathbb S^m)$, the variation
$w+\varepsilon\psi$ has normal speed $\psi\sinh\rho/v$ at
$\varepsilon=0$. In fact, $d\rho/dw=\sinh\rho$ and the variation
is induced by $\chi(r)\psi(\theta)\sinh r\,\partial_r$, where
$\chi\in C_c^\infty((0,\infty))$ is equal to one near $\Sigma_s$.
Differentiating the area using \eqref{eq:radial-geometry} and
applying \eqref{eq:weak-level-full-variation}, we obtain
\begin{equation}\label{eq:radial-first-variation}
 \int_{\mathbb S^m}\sinh^m\rho
 \left(\frac{\langle Dw,D\psi\rangle_\sigma}{v}
       +m\cosh\rho\,v\psi\right)d\sigma
 =\int_{\mathbb S^m}H\sinh^{m+1}\rho\,\psi\,d\sigma,
\end{equation}
where $H=H(\cdot,s)$. As $\rho$ is Lipschitz and bounded away
from zero, we may test \eqref{eq:radial-first-variation} with
$\psi/\sinh^m\rho$ by approximation. Using
$D\log\sinh\rho=\cosh\rho\,Dw$, we deduce that
\begin{equation}\label{eq:radial-equation}
 \operatorname{div}_\sigma\!\left(\frac{Dw}{v}\right)
 =\frac{m\cosh\rho}{v}-H\sinh\rho=:F
\end{equation}
in the weak sense on $\mathbb S^m$. By
\eqref{eq:weak-level-full-variation}, $F\in L^\infty(\mathbb S^m)$.

We would like to differentiate~\eqref{eq:radial-equation} to obtain an equation for the first derivatives of $w$. Since we have only a bound for $F$, we take difference quotients along rotations of the sphere. The advantage of this choice is that the left hand side is invariant under rotations, while the difference quotient of $F$ can be written as the divergence of a uniformly bounded vector field.

Let $R_h$ be a one-parameter group of rotations of $\mathbb S^m$
generated by a Killing field $K$. For $h>0$, set
\begin{equation*}
 w_h=\frac{w\circ R_h-w}{h},\qquad
 \overline F_h=\frac1h\int_0^h F\circ R_\tau\,d\tau.
\end{equation*}
Since $\operatorname{div}_\sigma K=0$, we have
\begin{equation*}
 \frac{F\circ R_h-F}{h}=K(\overline F_h)
 =\operatorname{div}_\sigma(\overline F_h K)
\end{equation*}
in the sense of distributions. Taking the difference quotient of
\eqref{eq:radial-equation} and using the invariance of $\sigma$
under $R_h$, we obtain
\begin{equation}\label{eq:radial-difference-equation}
 D_i(a_h^{ij}D_jw_h)=D_i(\overline F_h K^i),
\end{equation}
where
\begin{equation*}
 a_h^{ij}=\int_0^1\left(
 \frac{\sigma^{ij}}{(1+|z|_\sigma^2)^{1/2}}
 -\frac{z^iz^j}{(1+|z|_\sigma^2)^{3/2}}\right)d\lambda,\qquad
 z=(1-\lambda)Dw+\lambda D(w\circ R_h).
\end{equation*}
Set $L=\|Dw\|_{L^\infty(\mathbb S^m)}$. As $|z|_\sigma\leq L$,
we have for any covector $\xi$
\begin{equation}\label{eq:radial-ellipticity}
 (1+L^2)^{-3/2}|\xi|_\sigma^2
 \leq a_h^{ij}\xi_i\xi_j\leq|\xi|_\sigma^2.
\end{equation}
By \eqref{eq:radial-ellipticity}, the interior H\"older estimate
\cite[Theorem~8.24, (8.68)]{GilbargTrudinger2001} applied to
\eqref{eq:radial-difference-equation} in local coordinates gives
\begin{equation}\label{eq:rotation-holder}
 \|w_h\|_{C^\beta(\mathbb S^m)}
 \leq C\bigl(\|w_h\|_{L^2(\mathbb S^m)}
       +\|\overline F_h K\|_{L^{2m}(\mathbb S^m)}\bigr)
 \leq C\|K\|_\infty\bigl(L+\|F\|_\infty\bigr),
\end{equation}
where $C$ and $\beta\in(0,1)$ depend only on $m$ and $L$.
Since $w_h\to Kw$ almost everywhere as $h\to0$, it follows from
\eqref{eq:rotation-holder} that $Kw$ has a $C^\beta$ representative.
The rotation fields span each tangent space of $\mathbb S^m$.
Hence $w,\rho\in C^{1,\beta}(\mathbb S^m)$.

By \eqref{eq:radial-geometry}, the support function of $\Sigma_s$
satisfies
\begin{equation}\label{eq:radial-support}
 0<\frac{\sinh(\min_{\mathbb S^m}\rho)}{\sqrt{1+L^2}}
 \leq\langle\sinh r\,\partial_r,\nu\rangle
 =\frac{\sinh\rho}{v}\leq\sinh(\max_{\mathbb S^m}\rho).
\end{equation}
In view of \eqref{eq:weak-level-full-variation} and
\eqref{eq:radial-support}, we can apply the approximation argument
of Li and the third author
\cite[Lemmas~4.1-4.2 and the proof of Theorem~1.2]{LiWei2017}.
Indeed, in the zero mass case the warping function is $\sinh r$
and $\operatorname{Ric}=-m\bar g$. The terms involving the mass in
the evolution equations for $H$ and the support function vanish.
The lower bound for $H$ in \cite[Lemma~4.1]{LiWei2017} thus holds
uniformly for the approximating flows on each compact time interval
in $(0,\infty)$, since the initial support functions remain bounded
above and away from zero under $C^1$ approximation by
\eqref{eq:radial-support}.

Put $F_0=E_s$ and let $F_\tau$, $\tau>0$, be the domains enclosed by
the resulting smooth flow. Each $\partial F_\tau$ is strictly mean
convex and strictly star-shaped with respect to $o$. Its radial
function $\rho(\cdot,\tau)$ satisfies
\begin{equation}\label{eq:smooth-radial-limit}
 \frac{\partial\rho}{\partial\tau}
 =\frac{1}{H\langle\nu,\partial_r\rangle}>0,\qquad
 \lim_{\tau\downarrow0}\|\rho(\cdot,\tau)-\rho\|_{C^0(\mathbb S^m)}=0.
\end{equation}

It remains to show that $F_\tau=E_{s+\tau}$ for $\tau>0$. To apply the comparison principle without making any assumption on the behavior of the speed as $\tau\downarrow0$, we start the smooth flow at a small positive time.
For $\varepsilon>0$, choose $B_R(o)\Subset F_\varepsilon$.
Comparison with the expanding sphere whose arrival time is given by
\eqref{eq:spherical-arrival} yields
$\bigcup_{t>0}F_{\varepsilon+t}=\mathbb H^n$. By
\cref{lem:smooth-flow-weak} and \cite[Lemma~1.2]{HuiskenIlmanen2001},
$\{F_{\varepsilon+t}\}_{t\geq0}$ is a proper weak flow from
$F_\varepsilon$. For any $a>0$, \eqref{eq:weak-function-minimization}
is invariant under the translation $u\mapsto u-a$, so that
$\{E_{a+t}\}_{t\geq0}$ is a weak flow from $E_a$.

We can therefore compare the smooth flow starting from $F_\varepsilon$ with the weak flow starting from $E_s$ and from a slightly later level. Fix $\tau>0$ and let $0<\delta<\tau$. Since $u$ is continuous,
$\overline{E_s}\subset E_{s+\delta}$. By
\eqref{eq:smooth-radial-limit} we can choose $0<\varepsilon<\delta$
such that $E_s\subset F_\varepsilon\subset E_{s+\delta}$.
Applying \cref{lem:weak-comparison} for time $\tau-\delta$ gives
\begin{equation}\label{eq:radial-flow-comparison}
 E_{s+\tau-\delta}\subset F_{\tau-\delta+\varepsilon}
 \subset E_{s+\tau}.
\end{equation}
Since $0<\varepsilon<\delta$, it follows from
\eqref{eq:smooth-radial-limit} and \eqref{eq:radial-flow-comparison}
that
\begin{equation*}
 E_{s+\tau-\delta}\subset F_\tau,\qquad
 F_{\tau-\delta}\subset E_{s+\tau}.
\end{equation*}
Taking the union over $0<\delta<\tau$ gives $E_{s+\tau}=F_\tau$.
Finally, \eqref{eq:smooth-radial-limit} implies
\begin{equation*}
 E_s^+=\operatorname{int}\bigcap_{\tau>0}E_{s+\tau}
 =\operatorname{int}\bigcap_{\tau>0}F_\tau
 =\operatorname{int}\overline{F_0}=E_s.
 \qedhere
\end{equation*}
\end{proof}

\begin{proof}[Proof of \cref{thm:main-eventual-smoothness}]
We now apply~\cref{prop:radial-continuation} to the radial graphs obtained by Harvie. Let $r_-$, $r_+$ and $T_H$ be as in~\eqref{eq:explicit-smoothing-time}.
Since $\Omega$ and its exterior are connected, $\partial\Omega$
is connected by the Jordan-Brouwer separation theorem. By
Harvie \cite[Theorem~1.1]{Harvie2026}, for each $t>T_H$
the hypersurface $\Sigma_t$ is a Lipschitz radial graph
$r=\rho(\theta,t)$ with respect to $o$ and satisfies
\begin{equation}\label{eq:Harvie-radial-slope}
 |D\rho|_\sigma\leq
 \frac{\sinh r_+\,\sinh\rho}{\sqrt{\sinh^2\rho-\sinh^2r_+}}
 \quad\text{a.e. on }\mathbb S^m.
\end{equation}
Applying \cref{prop:radial-continuation} at $s\in(T_H,t)$ gives
smoothness, strict mean convexity and strict star-shapedness at
time $t$. Thus \eqref{eq:Harvie-radial-slope} holds everywhere.
By \eqref{eq:weak-spherical-trapping} and \eqref{eq:explicit-smoothing-time},
\begin{equation}\label{eq:radial-inner-bound}
 \sinh\rho(\theta,t)\geq e^{t/m}\sinh r_-
 =e^{(t-T_H)/m}\sinh r_+.
\end{equation}
Combining \eqref{eq:radial-geometry}, \eqref{eq:Harvie-radial-slope}
and \eqref{eq:radial-inner-bound}, we obtain
\begin{equation}\label{eq:quantitative-radial-angle}
 \langle\nu,\partial_r\rangle
 =\left(1+\frac{|D\rho|_\sigma^2}{\sinh^2\rho}\right)^{-1/2}
 \geq\sqrt{1-\frac{\sinh^2 r_+}{\sinh^2\rho}}
 \geq\sqrt{1-e^{-2(t-T_H)/m}}.
\end{equation}
Letting $t\to\infty$ in \eqref{eq:quantitative-radial-angle}
gives \eqref{eq:main-angle-limit}.
\end{proof}

\section{A weighted Heintze-Karcher inequality for sets of finite perimeter}
\label{sec:singular-HK}

We now turn to the weighted Minkowski inequalities. Fix $p\in\mathbb H^n$ and let $f=f_p$. One of the quantities which occurs in the proof is the weighted volume of the evolving region. Along a smooth solution of~\eqref{eq:classical-IMCF-introduction} the Heintze-Karcher inequality~\eqref{eq:singular-weighted-HK} gives
\begin{equation*}
 \frac{d}{dt}\int_{E_t}f\,dV
 =\int_{\Sigma_t}\frac fH\,d\mu_t
 \geq\frac nm\int_{E_t}f\,dV.
\end{equation*}
Brendle \cite[Theorem~3.5]{Brendle2013} proved a weighted form
of the Heintze-Karcher inequality \cite{HeintzeKarcher1978} for
smooth strictly mean convex hypersurfaces in warped products.
In hyperbolic space Harvie \cite[Theorem~4.4]{Harvie2026} extended
\eqref{eq:singular-weighted-HK} to $C^1$ boundaries with bounded
nonnegative weak mean curvature. For sets of finite perimeter,
Santilli \cite[Theorem~4.2]{Santilli2024} proved the Euclidean
inequality. Maggi and Santilli \cite[Theorem~6.1]{MaggiSantilli2025}
proved a weighted inequality assuming in particular that the smooth
part of the boundary has full measure.

For our purposes it is important that the estimate apply to the weak levels even in the presence of singularities. We shall prove the following inequality for sets of finite perimeter under hypotheses which hold for every $E_t$, $t>0$, by~\eqref{eq:boundary-equals-support} and~\eqref{eq:weak-level-full-variation}. In the proof we obtain an upper bound for the parameter in the normal map in terms of the inradius of the set. Retaining this bound gives the remainder in~\eqref{eq:weighted-volume-remainder} which we shall use in proving rigidity.

\begin{samepage}
\begin{proposition}\label[proposition]{prop:singular-weighted-HK}
Let $E\Subset\mathbb H^n$ be a nonempty open set of finite
perimeter. Write $\Gamma=\partial E$ and
$\mu=\mathcal H^m_{\bar g}\llcorner\partial^*E$. Suppose that
$\Gamma=\operatorname{spt}\mu$ and
$\mathcal H^m_{\bar g}(\Gamma\setminus\partial^*E)=0$. Suppose
also that for some $H\in L^\infty(\mu)$,
\begin{equation}\label{eq:HK-first-variation}
 \delta_{\bar g}\mathbf V_E(X)
 =\int_{\partial^*E}H\langle X,\nu_E\rangle_{\bar g}\,d\mu
 \qquad\text{for all }X\in C_c^1(T\mathbb H^n).
\end{equation}
Let $r_{\rm in}$ be the inradius of $E$ and put
$\theta=\tanh r_{\rm in}$. Then
\begin{equation}\label{eq:inradius-HK}
 \int_E f\,dV
 \leq\int_{\partial^*E} f\int_0^\theta
 \left(1-\frac{sH}{m}\right)_+^m\,ds\,d\mu,
\end{equation}
where $a_+=\max\{a,0\}$. In particular, if $H\geq0$ almost
everywhere, then
\begin{equation}\label{eq:singular-weighted-HK}
 m\int_{\partial^*E}\frac fH\,d\mu\geq n\int_E f\,dV,
\end{equation}
with the convention that $f/H=+\infty$ on $\{H=0\}$.
\end{proposition}
\end{samepage}

\begin{proof}
We first show that, up to a set of measure zero, the boundary can be covered by pieces of $C^2$ hypersurfaces whose mean curvature agrees with $H$ on these pieces. For this purpose it is convenient to work in the Poincar\'e ball model, in which we write $\bar g=\lambda^2\delta$,
where $\delta$ is the Euclidean metric on $\mathbb B^n$ and
$\lambda(y)=2/(1-|y|^2)$. Set $\nu_\delta=\lambda\nu_E$ and
$d\mu_\delta=\lambda^{-m}d\mu$. Since
\begin{equation*}
 \operatorname{div}^{\bar g}_{\partial^*E}X
 =\operatorname{div}^{\delta}_{\partial^*E}X+mX(\log\lambda),
\end{equation*}
taking $X=\lambda^{-m}W$ in \eqref{eq:HK-first-variation} gives
\begin{equation}\label{eq:HK-euclidean-variation}
 \int_{\partial^*E}\operatorname{div}^{\delta}_{\partial^*E}W\,d\mu_\delta
 =\int_{\partial^*E}\bigl(\lambda H-m\nu_\delta(\log\lambda)\bigr)
 \langle W,\nu_\delta\rangle_\delta\,d\mu_\delta
\end{equation}
for any $W\in C_c^1(T\mathbb B^n)$.

By \eqref{eq:HK-euclidean-variation} the Euclidean integral
varifold associated with $\partial^*E$ has locally bounded first
variation. By Menne's second-order rectifiability theorem
\cite[Theorem~1]{Menne2013}, countably many $C^2$ hypersurfaces
$S_j$ cover $\mu$-almost all of $\partial^*E$. The tangent plane
and the Euclidean mean curvature vector of $S_j$ agree with those
of the varifold almost everywhere on $S_j\cap\partial^*E$.

Taking both orientations on each coordinate patch, we may choose
pairwise disjoint Borel sets $G_j\subset S_j\cap\partial^*E$
covering $\mu$-almost all of $\partial^*E$ such that the Euclidean
unit normal of $S_j$ agrees with $\nu_\delta$ on $G_j$. By
\eqref{eq:HK-euclidean-variation} the Euclidean mean curvature
$H_j^\delta$ equals $\lambda H-m\nu_\delta(\log\lambda)$ almost
everywhere on $G_j$. Thus, writing $\nu_j$ and $A_j$ for the
hyperbolic unit normal and Weingarten map of $S_j$, we have
after discarding a null set
\begin{equation}\label{eq:HK-pieces}
 \nu_j=\nu_E,\qquad
 \operatorname{tr}A_j
 =\lambda^{-1}\bigl(H_j^\delta+m\nu_\delta(\log\lambda)\bigr)=H
 \qquad\text{on }G_j.
\end{equation}
By the density theorem we may further assume that each $x\in G_j$
is a point of density one of $G_j$ in $S_j$. Since
$\mathcal H^m_{\bar g}(\Gamma\setminus\partial^*E)=0$, it follows that
\begin{equation}\label{eq:HK-discarded}
 \mathcal H^m_{\bar g}(Z)=0,\qquad
 Z=\Gamma\setminus\bigcup_jG_j.
\end{equation}

We can now define a normal map on each of the pieces $G_j$. The reason for using the hyperboloid model in this part of the proof is that the weight $f$ occurs naturally as the Jacobian of the projection onto the spatial coordinates. We realize $\mathbb H^n$ as the upper sheet of the unit hyperboloid in
$\mathbb R^{1,n}$ and take $p=(1,0)$. Denote by $\pi$ the
projection $(x_0,Y)\mapsto Y$. In the coordinates
$x=(\sqrt{1+|Y|^2},Y)$ the hyperbolic metric is
$I-Y\otimes Y/(1+|Y|^2)$. Hence
\begin{equation}\label{eq:HK-projection}
 \operatorname{Jac}_{\mathbb H^n}\pi(x)=x_0=f(x),\qquad
 |\pi(E)|=\int_E f\,dV.
\end{equation}
As in F.~Li \cite[(5.3) and Proposition~5.2]{Li2026HK}, we
consider the projected normal map
\begin{equation*}
 \Phi_j:S_j\times\mathbb R\longrightarrow\mathbb R^n,\qquad
 \Phi_j(x,s)=\pi(x-s\nu_j(x)).
\end{equation*}
Let $D_j=\{(x,s)\in G_j\times(0,\theta]:I-sA_j(x)\geq0\}$.
We claim that
\begin{equation}\label{eq:HK-cover}
 \Bigl|\pi(E)\setminus\bigcup\nolimits_j\Phi_j(D_j)\Bigr|=0.
\end{equation}

To prove \eqref{eq:HK-cover}, observe that
$\exp_x(-r\nu_j(x))=x\cosh r-\nu_j(x)\sinh r$ and hence
\begin{equation}\label{eq:HK-normal-geodesic}
 \Phi_j(x,\tanh r)=\frac{\pi(\exp_x(-r\nu_j(x)))}{\cosh r}.
\end{equation}
Given $Y\in\pi(E)$, define $q_r\in\mathbb H^n$ by
$\pi(q_r)=Y\cosh r$. The continuous function
$r\mapsto d_{\mathbb H}(q_r,E^c)-r$ is positive at zero since
$q_0\in E$, and nonpositive at $r_{\rm in}$ by the definition
of the inradius. At a zero $R\in(0,r_{\rm in}]$ we can choose
$x\in\Gamma$ such that
\begin{equation}\label{eq:HK-contact}
 B_R(q_R)\subset E,\qquad x\in\partial B_R(q_R)\cap\Gamma,\qquad
 \pi(q_R)=Y\cosh R.
\end{equation}

The point of contact in~\eqref{eq:HK-contact} could lie in the exceptional set $Z$, where we have no normal map. To see that this happens only for a set of $Y$ of measure zero, we consider all normal vectors based at points of $Z$ which can arise from such a contact. Set
\begin{equation*}
 \mathcal N_Z=\{(x,v)\in T\mathbb H^n:x\in Z,\,
 0<|v|_{\bar g}=d_{\mathbb H}(\exp_x v,\Gamma)\leq r_{\rm in}\}.
\end{equation*}
If the ball in \eqref{eq:HK-contact} touches $\Gamma$ at a point
$x\in Z$, then $v=\exp_x^{-1}q_R$ satisfies
\begin{equation*}
 (x,v)\in\mathcal N_Z,\qquad
 Y=\frac{\pi(\exp_x v)}{\cosh |v|_{\bar g}}=:\Psi(x,v).
\end{equation*}
By \eqref{eq:HK-first-variation}, the generalized mean curvature
vector of $\mathbf V_E$ is $-H\nu_E$ and is essentially bounded
with respect to $\mu$. It follows from White's theorem
\cite[Theorem~3.1]{MaggiSantilli2025} that
$\Gamma=\operatorname{spt}\mu$ is a White
$(m,\|H\|_{L^\infty(\mu)})$-set. For each $(x,v)\in\mathcal N_Z$, the point $x$ is a nearest
point of $\Gamma$ to $\exp_x v$. Thus $v$ belongs to the
normal bundle of $\Gamma$ at $x$ in the sense of
\cite[Section~2.1]{MaggiSantilli2025}. In particular,
$\mathcal N_Z\subset N\Gamma\llcorner Z$.
Since $\mathcal H^m_{\bar g}(\Gamma)=P(E)<\infty$ and
$\mathcal H^m_{\bar g}(Z)=0$, the Lusin property of the normal
bundle \cite[Theorem~3.3]{MaggiSantilli2025} gives
$\mathcal H^n(\mathcal N_Z)=0$. As $\Psi$ is locally Lipschitz
away from the zero section, we obtain
\begin{equation}\label{eq:HK-exception}
 |\Psi(\mathcal N_Z)|=0.
\end{equation}

Suppose now that $Y\in\pi(E)\setminus\Psi(\mathcal N_Z)$. Then
$x\in G_j$ for some $j$. By \eqref{eq:HK-contact}, the interior
tangent half-space of $B_R(q_R)$ at $x$ is contained in that of
$E$ and hence the two coincide. Thus $q_R=\exp_x(-R\nu_j(x))$
by \eqref{eq:HK-pieces}. It follows from
\eqref{eq:HK-normal-geodesic} and \eqref{eq:HK-contact} that
\begin{equation*}
 Y=\Phi_j(x,s),\qquad s=\tanh R\leq\tanh r_{\rm in}=\theta.
\end{equation*}

To complete the proof of~\eqref{eq:HK-cover} we have to show that $I-sA_j(x)\geq0$. Here some care is needed since the ball touches $\Gamma$ at $x$ and we only know that the piece $G_j$ of $S_j$ lies in $\Gamma$. Let
$b=\cosh d_{\mathbb H}(q_R,\cdot)$. By \eqref{eq:HK-contact},
$b\geq b(x)$ on $G_j$. Since $\bar\nabla b(x)=\sinh R\,\nu_j(x)$,
$x$ is a critical point of $b|_{S_j}$. If $\nabla^2_{S_j}b$ had
a negative eigenvalue at $x$, Taylor's formula in local coordinates
would give $b<b(x)$ in a cone of positive density at $x$.
This contradicts the fact that $G_j$ has density one in $S_j$
at $x$. Using $\bar\nabla^2b=b\bar g$, we obtain for $e\in T_xS_j$
\begin{equation*}
 0\leq\nabla^2_{S_j}b(e,e)
 =\cosh R\,|e|_{\bar g}^2-\sinh R\,\langle A_je,e\rangle_{\bar g}
 =\cosh R\,\langle(I-sA_j)e,e\rangle_{\bar g}.
\end{equation*}
Thus $(x,s)\in D_j$ and \eqref{eq:HK-cover} follows from
\eqref{eq:HK-exception}.

Having established~\eqref{eq:HK-cover}, we estimate the volume of the images by computing the Jacobian of $\Phi_j$. Let $D$ denote the flat connection on $\mathbb R^{1,n}$. For
$e\in T_xS_j$, we have $D_e\nu_j=\bar\nabla_e\nu_j=A_je$
since $\langle e,\nu_j\rangle_{\bar g}=0$. Hence
\begin{equation*}
 d\Phi_j(e,a)=\pi\bigl((I-sA_j)e-a\nu_j\bigr).
\end{equation*}
Here $(I-sA_j)e-a\nu_j$ belongs to $T_x\mathbb H^n$. Taking an
orthonormal frame of principal directions at $x$ and using
\eqref{eq:HK-projection}, we obtain
\begin{equation}\label{eq:HK-jacobian}
 \operatorname{Jac}\Phi_j(x,s)=f(x)|\det(I-sA_j(x))|.
\end{equation}
Each $\Phi_j$ is locally Lipschitz. Applying the area formula
\cite[Theorem~11.6]{Maggi2012} in coordinate patches and using
\eqref{eq:HK-projection}, \eqref{eq:HK-cover} and
\eqref{eq:HK-jacobian}, we obtain
\begin{equation}\label{eq:HK-area-bound}
 \int_E f\,dV\leq\sum_j|\Phi_j(D_j)|
 \leq\sum_j\int_{D_j} f(x)\det(I-sA_j(x))\,ds\,d\mu(x).
\end{equation}
On $D_j$ the eigenvalues of $I-sA_j$ are nonnegative. By the
arithmetic-geometric mean inequality and \eqref{eq:HK-pieces},
\begin{equation}\label{eq:HK-determinant}
 \det(I-sA_j)\leq\left(\frac{\operatorname{tr}(I-sA_j)}m\right)^m
 =\left(1-\frac{sH}{m}\right)_+^m.
\end{equation}
Substituting \eqref{eq:HK-determinant} into \eqref{eq:HK-area-bound}
and enlarging $D_j$ to $G_j\times(0,\theta]$ gives
\eqref{eq:inradius-HK}, since the $G_j$ are pairwise disjoint.

Suppose now that $H\geq0$ almost everywhere. If
$\mu(\{H=0\})>0$, then \eqref{eq:singular-weighted-HK} is
immediate. For $H>0$ and any $\theta>0$ we have
\begin{equation}\label{eq:HK-inner-integral}
 \int_0^\theta\left(1-\frac{sH}{m}\right)_+^m\,ds
 =\frac{m}{nH}\left[1-\left(1-\frac{\theta H}{m}\right)_+^n\right]
 \leq\frac{m}{nH}.
\end{equation}
The inequality \eqref{eq:singular-weighted-HK} now follows from
\eqref{eq:inradius-HK} and \eqref{eq:HK-inner-integral}.
\end{proof}

\begin{remark}\label[remark]{rem:HK-offcenter-equality}
Let $B$ be a geodesic ball of radius $R$. Integrating
$\Delta_{\partial B}f=mf-H\nu(f)$ over $\partial B$ and using
$H=m\coth R$ and $\bar\Delta f=nf$, we obtain
\begin{equation*}
 m\int_{\partial B}\frac fH\,d\mu
 =\int_{\partial B}\nu(f)\,d\mu=n\int_B f\,dV.
\end{equation*}
Thus equality in \eqref{eq:singular-weighted-HK} holds for
geodesic balls with arbitrary centers and for finite unions of
balls with pairwise disjoint closures. On a component of radius
$R$ we have $m/H=\tanh R\leq\tanh r_{\rm in}$. It follows from
\eqref{eq:HK-inner-integral} that equality also holds in
\eqref{eq:inradius-HK}.
\end{remark}

\section{Weighted Minkowski inequalities and rigidity}\label{sec:Minkowski}

In this section we prove~\cref{thm:main-hyperbolic-Minkowski}. Following Harvie~\cite[Sections~5--6]{Harvie2026}, we compare the growth of the weighted total mean curvature with that of the weighted volume. The inequality proved in the preceding section gives the required lower bound for the growth of the volume. We begin with the upper bound for the growth of the surface integral. It is convenient to treat the unweighted integral at the same time, since the two estimates follow from the same divergence identity.

Let $u$ be the proper weak solution starting from a smooth bounded
domain $\Omega\Subset\mathbb H^n$ with connected exterior. Fix
$p\in\mathbb H^n$ and write $f=f_p$. For $t>0$, set
\begin{equation*}
 A(t)=P(E_t),\qquad \mathcal V(t)=\operatorname{Vol}(E_t),\qquad
 B(t)=\int_{E_t}f\,dV.
\end{equation*}
For $w=f$ or $w=1$, let
\begin{equation*}
 S_w(t)=\int_{\partial^*E_t}wH(\cdot,t)\,d\mu_t,\qquad
 S(t)=S_f(t),\qquad M(t)=S_1(t).
\end{equation*}
At $t=0$ we take $E_0^+=\Omega^+$, $\mu_0^+$ and $H_{\Omega^+}$
in place of $E_t$, $\mu_t$ and $H(\cdot,t)$, respectively. By
\eqref{eq:preliminary-hull-area-law},
\begin{equation}\label{eq:hull-area}
 A(t)=e^t A(0),\qquad A(0)=P(\Omega^+),\qquad t\geq0.
\end{equation}
The functions $\mathcal V$ and $B$ are left continuous for $t>0$
and right continuous at $t=0$ by the nestedness of the sets $E_t$
and \eqref{equ-uleqt}. For $S$ and $M$ the same continuity
properties follow from \eqref{eq:left-H-endpoint} and
\eqref{eq:right-H-endpoint}. In the rest of the paper we put
$\alpha=(m-1)/m$.

\subsection{Growth of the surface integrals}

Since $\bar\Delta f=nf$, the divergence theorem gives
\begin{equation}\label{eq:weighted-flux-integral}
 \int_{\partial^*E_t}\nu(f)\,d\mu_t=nB(t),\qquad t>0.
\end{equation}
Suppose first that $\Sigma_t$ is a smooth solution of
\eqref{eq:classical-IMCF-introduction}. For $(w,b)=(f,f)$ or
$(1,0)$ we have $\bar\nabla^2w=b\bar g$. Denoting the second
fundamental form of $\Sigma_t$ by $h_{\Sigma_t}$, we have
\begin{equation*}
 \partial_tH=-\Delta_{\Sigma_t}\frac1H-\frac{|h_{\Sigma_t}|^2-m}{H},
 \qquad \partial_t d\mu_t=d\mu_t,\qquad
 \Delta_{\Sigma_t}w=mb-H\nu(w).
\end{equation*}
Differentiating $S_w$ and integrating by parts, we obtain
\begin{equation}\label{eq:smooth-weighted-curvature-evolution}
 \frac{d}{dt}\int_{\Sigma_t}wH\,d\mu_t
 =\int_{\Sigma_t}\left\{2\nu(w)+w\left(H-\frac{|h_{\Sigma_t}|^2}{H}\right)
       +\frac{m(w-b)}{H}\right\}d\mu_t.
\end{equation}
Since $|h_{\Sigma_t}|^2\geq H^2/m$ and
$\mathcal V'(t)=\int_{\Sigma_t}H^{-1}\,d\mu_t$, it follows from
\eqref{eq:weighted-flux-integral} and
\eqref{eq:smooth-weighted-curvature-evolution} that
\begin{equation*}
 S'(t)\leq\alpha S(t)+2nB(t),\qquad
 M'(t)\leq\alpha M(t)+m\mathcal V'(t).
\end{equation*}
For the weak flow the volume may increase discontinuously at a jump. We shall see that both estimates continue to hold if we interpret the derivatives as measures. In particular, the last term in the second inequality includes the volume swept out in a jump.

\begin{lemma}\label[lemma]{lem:weak-weighted-surface-growth}
We have $S,M\in BV_{\mathrm{loc}}((0,\infty))$ and
\begin{align}
 dS&\leq(\alpha S+2nB)\,dt, \label{eq:weak-S-growth}\\
 dM&\leq\alpha M\,dt+m\,d\mathcal V \label{eq:bgl-weak-measures}
\end{align}
as measures on $(0,\infty)$.
\end{lemma}

\begin{proof}
We use the elliptic regularization of Huisken and Ilmanen
\cite[\S 3]{HuiskenIlmanen2001}.
Choose $R$ such that $\overline\Omega\subset B_R(p)$. The function
$\psi_R$ in \eqref{eq:spherical-arrival} is smooth with nonvanishing
gradient outside $B_R(p)$ and serves as a barrier at infinity.
Choose $R_i\to\infty$ with $L_i=\psi_R(R_i)>2$.
For a sequence $\varepsilon_i\downarrow0$ we obtain smooth solutions
$u_i$ on $B_{R_i}(p)\setminus\overline\Omega$ of
\begin{equation}\label{eq:regularized-divergence}
 \operatorname{div}X_i=h_i,\qquad
 X_i=\frac{\bar\nabla u_i}{h_i},\qquad
 h_i=\sqrt{|\bar\nabla u_i|^2+\varepsilon_i^2},
\end{equation}
with $u_i=0$ on $\partial\Omega$ and $u_i=L_i-2$ on $\partial B_{R_i}(p)$.
By \cite[(3.7)--(3.9)]{HuiskenIlmanen2001}, $u_i\geq\psi_R-2$
on $B_{R_i}(p)\setminus B_R(p)$ and for any compact set
$K\subset\mathbb H^n\setminus\overline\Omega$ we have
\begin{equation}\label{eq:regularized-gradient-bound}
 \sup_K|\bar\nabla u_i|\leq C(K)
 \qquad\text{for all sufficiently large }i.
\end{equation}
After passing to a subsequence, the functions $u_i$ converge
locally uniformly to a proper weak solution starting from $\Omega$.
By \cref{lem:weak-comparison} the limit is $u$ on the exterior.

\medskip
\noindent\emph{Convergence of the gradients.}
By the coarea formula and~\eqref{eq:common-good-times}, integrating $S_w(t)$ against a function of time gives an integral involving $w|\bar\nabla u|^2$ in the ambient space. To pass to the limit in this term we need more than weak convergence of the gradients. Setting $U=\{u>0\}$ and $g=|\bar\nabla u|$, we first show that
\begin{equation}\label{eq:regularized-strong-gradient}
 \bar\nabla u_i\longrightarrow\bar\nabla u
 \qquad\text{strongly in }L^2_{\mathrm{loc}}(U).
\end{equation}
By \eqref{eq:regularized-gradient-bound} and the local uniform
convergence of $u_i$ to $u$, we have
$\bar\nabla u_i\rightharpoonup^*\bar\nabla u$ in
$L^\infty_{\mathrm{loc}}(U)$. Let $\nu=\bar\nabla u/g$ on
$\{g>0\}$ and $\nu=0$ on $\{g=0\}$. We first compare the directions of the gradients by showing that
\begin{equation}\label{eq:regularized-normal}
 D_i:=h_i-\langle\bar\nabla u_i,\nu\rangle\longrightarrow0
 \qquad\text{in }L^1_{\mathrm{loc}}(U).
\end{equation}
In fact, since $\langle\bar\nabla u,X_i\rangle\leq g$ and
$h_i-\langle\bar\nabla u_i,X_i\rangle=\varepsilon_i^2/h_i$,
we have
\begin{equation}\label{eq:normal-comparison}
 0\leq D_i\leq\varepsilon_i+
 \langle\bar\nabla u_i-\bar\nabla u,X_i-\nu\rangle.
\end{equation}
Let $0\leq\chi\in C_c^\infty(U)$. For all large $i$, the support
of $\chi$ lies in the domain of $u_i$. Multiplying
\eqref{eq:normal-comparison} by $\chi$, integrating by parts and
using \eqref{eq:regularized-divergence}, we have
\begin{align*}
 0\leq\int_U\chi D_i\,dV
 \leq&\varepsilon_i\int_U\chi\,dV
 -\int_U(u_i-u)\bigl(\chi h_i+\langle\bar\nabla\chi,X_i\rangle\bigr)\,dV\\
 &-\int_U\chi\langle\bar\nabla u_i-\bar\nabla u,\nu\rangle\,dV.
\end{align*}
The integral containing $u_i-u$ tends to zero by local uniform
convergence and \eqref{eq:regularized-gradient-bound}. Since
$\bar\nabla u_i\rightharpoonup^*\bar\nabla u$ locally in $L^\infty$,
the integral against $\chi\nu$ also tends to zero. This proves
\eqref{eq:regularized-normal}.

By \eqref{eq:regularized-gradient-bound} and
\eqref{eq:regularized-normal}, $h_i\rightharpoonup^*g$ in
$L^\infty_{\mathrm{loc}}(U)$. Set $P_i=I-X_i\otimes X_i$.
Since $|X_i|\leq1$ and $|\nu|\leq1$, we have
\begin{equation*}
 h_i|X_i-\nu|^2\leq2D_i,\qquad
 \bigl|\bar\nabla u_i\otimes(X_i-\nu)\bigr|^2\leq2h_iD_i.
\end{equation*}
Writing $h_iP_i=h_iI-\bar\nabla u_i\otimes X_i$ and using
\eqref{eq:regularized-normal} again, we obtain
\begin{equation}\label{eq:regularized-tensor-limit}
 h_iP_i\rightharpoonup^*g(I-\nu\otimes\nu)
 \qquad\text{in }L^\infty_{\mathrm{loc}}(U).
\end{equation}
The point of considering the tensors $h_iP_i$ is that their divergences can be expressed in terms of the first derivatives of $u_i$ alone. Indeed, the symmetry of $\bar\nabla^2u_i$ gives
$\bar\nabla_{X_i}\bar\nabla u_i=\bar\nabla h_i$.
Taking the divergence of $h_iP_i$ and using
\eqref{eq:regularized-divergence} gives
\begin{equation}\label{eq:regularized-first-variation}
 \operatorname{div}(h_iP_i)=-h_i\bar\nabla u_i.
\end{equation}
By \eqref{eq:inner-variation} we have
$\operatorname{div}(g(I-\nu\otimes\nu))=-g\bar\nabla u$ in the
sense of distributions on $U$. Hence \eqref{eq:regularized-tensor-limit}
and \eqref{eq:regularized-first-variation} imply that
$h_i\bar\nabla u_i\to g\bar\nabla u$ in distributions. By \eqref{eq:regularized-gradient-bound}, the vector fields
$h_i\bar\nabla u_i$ are locally uniformly bounded in $L^\infty$.
Approximating compactly supported $L^1$ vector fields by smooth
ones, we see that the distributional convergence implies
\begin{equation}\label{eq:regularized-vector-limit}
 h_i\bar\nabla u_i\rightharpoonup^*g\bar\nabla u
 \qquad\text{in }L^\infty_{\mathrm{loc}}(U).
\end{equation}
Testing \eqref{eq:regularized-vector-limit} against $\chi\nu$
and using \eqref{eq:regularized-normal}, we obtain
\begin{align*}
 \int_U\chi|\bar\nabla u_i|^2\,dV
 &=\int_U\chi\langle h_i\bar\nabla u_i,\nu\rangle\,dV
    +\int_U\chi(h_iD_i-\varepsilon_i^2)\,dV\\
 &\longrightarrow\int_U\chi|\bar\nabla u|^2\,dV.
\end{align*}
This proves \eqref{eq:regularized-strong-gradient} in view of
the weak convergence of $\bar\nabla u_i$. For a related argument
using $p$-harmonic approximation, see the proof of
\cite[Theorem~4.9]{BenattiPludaPozzetta2024}.

\medskip
\noindent\emph{A divergence identity.}
We next derive an analogue of~\eqref{eq:smooth-weighted-curvature-evolution} for the regularized equation~\eqref{eq:regularized-divergence}. Since we shall integrate over a region in $\mathbb H^n$, we write the evolution of the surface integrals in divergence form.
For simplicity we omit the index $i$ and write
$v=u_i$, $h=h_i$, $X=X_i$, $P=P_i$ and $\varepsilon=\varepsilon_i$.
Set
\begin{equation*}
 q=1-|X|^2=\frac{\varepsilon^2}{h^2},\qquad
 K=\bar\nabla_X X,\qquad L_w=w(hX-K)-P\bar\nabla w.
\end{equation*}
Write $DX(Y)=\bar\nabla_Y X$. Commuting covariant derivatives and
using $\operatorname{Ric}=-m\bar g$ and
\eqref{eq:regularized-divergence}, we have
\begin{equation*}
 \operatorname{div}K
 =\operatorname{tr}((DX)^2)+X(h)-m|X|^2.
\end{equation*}
Using $\operatorname{div}P=-hX-K$, $\operatorname{tr}P=m+q$
and $\bar\nabla^2w=b\bar g$, we obtain
\begin{align*}
 \operatorname{div}(hX-K)&=h^2-\operatorname{tr}((DX)^2)+m|X|^2,\\
 \operatorname{div}(P\bar\nabla w)
 &=(m+q)b-\langle hX+K,\bar\nabla w\rangle.
\end{align*}
Since $hX=\bar\nabla v$, it follows that
\begin{equation}\label{eq:weighted-flux}
 \begin{aligned}
 \operatorname{div}L_w
 =&w\bigl(h^2-\operatorname{tr}((DX)^2)\bigr)
       +2\langle\bar\nabla v,\bar\nabla w\rangle\\
 &+m(w-b)-(mw+b)q.
 \end{aligned}
\end{equation}

To estimate $\operatorname{tr}((DX)^2)$ in \eqref{eq:weighted-flux},
note that $P$ is positive definite and
\begin{equation*}
 DX=\frac1hP\bar\nabla^2v=P^{1/2}TP^{-1/2},\qquad
 T=\frac1hP^{1/2}(\bar\nabla^2v)P^{1/2}.
\end{equation*}
In particular, $T$ is symmetric, $\operatorname{tr}T=h$ and
$\operatorname{tr}((DX)^2)=|T|^2$. Applying the trace inequality directly to $T$ gives only $|T|^2\geq h^2/n$. To recover the coefficient $1/m$ in the estimate for the hypersurfaces, we observe that $P$ acts as the identity on vectors orthogonal to $X$ and $PX=qX$. In particular,
\begin{equation*}
 \langle T,P\rangle=\operatorname{tr}(DX\,P)
 =h-\langle K,X\rangle,\qquad |P|^2=m+q^2.
\end{equation*}
Completing the square, we get
\begin{equation}\label{eq:weighted-flux-square}
 \operatorname{tr}((DX)^2)
 =\left|T-\frac hmP\right|^2+\frac{h^2}{m}
   -\frac{2h}{m}\langle K,X\rangle-\frac{h^2q^2}{m^2}.
\end{equation}

\medskip
\noindent\emph{Passage to the limit.}
Fix $0<a<c$ and $0\leq\eta\in C_c^\infty((a,c))$. Since
$u(x)\to\infty$ as $x\to\infty$, we have
$D=\{a/2<u<c+1\}\Subset U$. For all large $i$, $v=u_i$ is defined
on $\overline D$ and $\eta(v)$ and $\eta'(v)$ vanish near
$\partial D$ by local uniform convergence.

Since $h^2q^2\leq\varepsilon^2$, the last term in~\eqref{eq:weighted-flux-square} tends uniformly to zero. The term involving $\langle K,X\rangle$ requires more care, since it contains second derivatives of $v$. We can avoid estimating these derivatives by integrating by parts. Indeed, differentiating
$|X|^2=1-\varepsilon^2/h^2$ along $X$, we have
$h\langle K,X\rangle=-\varepsilon^2X(1/h)$. For
$\psi=w\eta(v)$ or $w\eta'(v)$, integration by parts gives
\begin{equation}\label{eq:weighted-flux-error}
 \left|\int_D\psi h\langle K,X\rangle\,dV\right|
 =\varepsilon^2\left|\int_D\frac{X(\psi)+h\psi}{h}\,dV\right|
 \leq C\varepsilon.
\end{equation}
Here we used \eqref{eq:regularized-divergence} and
$\varepsilon^2/h\leq\varepsilon$. The constant $C$ depends only
on $n$, $D$, the bound for $|\bar\nabla u_i|$ on $\overline D$
in \eqref{eq:regularized-gradient-bound}, $\|w\|_{C^1(\overline D)}$
and $\|\eta\|_{C^2}$.

Since $P\bar\nabla v=q\bar\nabla v$, we have
\begin{equation}\label{eq:regularized-flux-pairing}
 \langle L_w,\bar\nabla v\rangle
 =w(h^2-\varepsilon^2)-wh\langle K,X\rangle
   -q\langle\bar\nabla v,\bar\nabla w\rangle.
\end{equation}
Multiplying \eqref{eq:weighted-flux} by $\eta(v)$ and integrating
by parts, we obtain from \eqref{eq:weighted-flux-square} and
\eqref{eq:regularized-flux-pairing}
\begin{equation}\label{eq:regularized-tested-identity}
 \begin{aligned}
 &-\int_D\eta'(v)wh^2\,dV
   +\int_D\eta(v)\left\{w\left|T-\frac hmP\right|^2+(mw+b)q\right\}dV\\
 =&\int_D\eta(v)\bigl(\alpha wh^2+
        2\langle\bar\nabla v,\bar\nabla w\rangle+m(w-b)\bigr)\,dV
        +\mathcal E_i,
 \end{aligned}
\end{equation}
where
\begin{equation*}
 \begin{aligned}
 \mathcal E_i
 =&\int_Dw\left(\frac2m\eta(v)-\eta'(v)\right)h\langle K,X\rangle\,dV\\
 &+\int_D\left\{\frac{w\eta(v)}{m^2}h^2q^2
       -\eta'(v)\bigl(w\varepsilon^2+
           q\langle\bar\nabla v,\bar\nabla w\rangle\bigr)\right\}dV.
 \end{aligned}
\end{equation*}
Since $h^2q^2\leq\varepsilon^2$ and $q|\bar\nabla v|\leq\varepsilon$,
it follows from \eqref{eq:weighted-flux-error} that
$|\mathcal E_i|\leq C\varepsilon_i$.

The second integral on the left of
\eqref{eq:regularized-tested-identity} is nonnegative for both
choices of $w$. This observation is particularly useful on the
critical set of $u$, where the strong convergence of the gradients
does not imply that $q_i$ tends to zero. Dropping this integral
and using \eqref{eq:regularized-strong-gradient} together with
the local uniform convergence of $u_i$, we obtain in the limit
\begin{equation}\label{eq:surface-integrals-limit}
 -\int_U\eta'(u)wg^2\,dV
 \leq\int_U\eta(u)\bigl(\alpha wg^2+
       2\langle\bar\nabla u,\bar\nabla w\rangle+m(w-b)\bigr)\,dV.
\end{equation}
Here $\eta(u)$ and $\eta'(u)$ are supported in $D$. By
\eqref{eq:common-good-times} and the coarea formula,
\begin{equation}\label{eq:surface-coarea}
 \int_U\zeta(u)wg^2\,dV
 =\int_0^\infty\zeta(t)S_w(t)\,dt,\qquad \zeta\in\{\eta,\eta'\}.
\end{equation}
For $w=f$, the term $m(w-b)$ vanishes. By the coarea formula
and \eqref{eq:weighted-flux-integral},
\begin{equation}\label{eq:weighted-flux-coarea}
 \int_U\eta(u)\langle\bar\nabla u,\bar\nabla f\rangle\,dV
 =\int_0^\infty\eta(t)\int_{\partial^*E_t}\nu(f)\,d\mu_t\,dt
 =n\int_0^\infty\eta(t)B(t)\,dt.
\end{equation}
Substituting \eqref{eq:surface-coarea} and
\eqref{eq:weighted-flux-coarea} into \eqref{eq:surface-integrals-limit}
gives \eqref{eq:weak-S-growth} in the sense of distributions.

For $w=1$ we have $b=0$ and $\bar\nabla w=0$, so the last term in~\eqref{eq:surface-integrals-limit} contributes $m\int_U\eta(u)\,dV$. We can identify this integral directly with the volume derivative. In fact, by Fubini's theorem,
\begin{equation}\label{eq:volume-test}
 \int_U\eta(u)\,dV
 =-\int_0^\infty\eta'(t)\mathcal V(t)\,dt
 =\int_{(0,\infty)}\eta(t)\,d\mathcal V(t).
\end{equation}
In particular, \eqref{eq:volume-test} includes the contribution
from $\{u>0,\,|\bar\nabla u|=0\}$. The distributional inequality
\eqref{eq:bgl-weak-measures} follows from
\eqref{eq:surface-integrals-limit}, \eqref{eq:surface-coarea}
and \eqref{eq:volume-test}.

For $0<t\leq c$, \eqref{eq:weak-level-full-variation} and
\eqref{eq:hull-area} give
\begin{equation*}
 0\leq M(t)\leq\Lambda A(c),\qquad
 0\leq S(t)\leq\Lambda A(c)\sup_{\overline{E_c}}f.
\end{equation*}
The right hand sides of \eqref{eq:weak-S-growth} and
\eqref{eq:bgl-weak-measures} are locally finite measures. Since a
positive distribution is a Radon measure, $S$ and $M$ are locally
of bounded variation.
\end{proof}

\begin{remark}
The estimate \eqref{eq:bgl-weak-measures} also follows from the
monotonicity formula of Benatti, Pluda and Pozzetta
\cite[(4.1) and Theorem~4.1]{BenattiPludaPozzetta2024}. Taking
their exponent equal to one and using
$\operatorname{Ric}(\nu,\nu)=-m$, we obtain
\begin{equation*}
 dM\leq\alpha M\,dt+
 m\left(\int_{\partial^*E_t}\frac1H\,d\mu_t\right)dt.
\end{equation*}
For any nonnegative $\eta\in C_c^\infty((0,\infty))$,
the coarea formula, \eqref{eq:common-good-times} and
\eqref{eq:volume-test} give
\begin{equation*}
 \int_0^\infty\eta(t)\int_{\partial^*E_t}\frac1H\,d\mu_t\,dt
 =\int_{\{u>0,\,|\bar\nabla u|>0\}}\eta(u)\,dV
 \leq\int_{(0,\infty)}\eta(t)\,d\mathcal V(t).
\end{equation*}
\end{remark}

\subsection{Weighted volume and monotonicity}

To make use of the estimate for $S$ in~\cref{lem:weak-weighted-surface-growth}, we next consider the growth of the weighted volume $B$. For $t\in\mathcal T$ as in~\cref{lem:weighted-H-endpoints-all-dimensions}, put
\begin{equation*}
 J(t)=\int_{\partial^*E_t}\frac{f}{H(\cdot,t)}\,d\mu_t.
\end{equation*}
By \eqref{eq:common-good-times}, $H(\cdot,t)>0$ at $\mu_t$-almost
every point of $\partial^*E_t$. Along a smooth flow $B'(t)=J(t)$.
In the weak flow there may be an additional contribution to the volume derivative from the critical set of $u$. To account for this we define
\begin{equation*}
 \mu_{\mathrm{crit}}(I)
 =\int_{\{u\in I,\,|\bar\nabla u|=0\}}f\,dV
\end{equation*}
for any Borel set $I\subset(0,\infty)$. We claim that
$J\in L^1_{\mathrm{loc}}((0,\infty))$ and
\begin{equation}\label{eq:bulk-critical-measure-decomposition}
 dB=J\,dt+\mu_{\mathrm{crit}}.
\end{equation}
For $0\leq\eta\in C_c^1((0,\infty))$, we apply Fubini's theorem
and then the coarea formula on $\{u>0,\,|\bar\nabla u|>0\}$.
Using \eqref{eq:common-good-times}, we obtain
\begin{align*}
 -\int_0^\infty\eta'(t)B(t)\,dt
 &=\int_{\{u>0\}}\eta(u)f\,dV\\
 &=\int_0^\infty\eta(t)J(t)\,dt
   +\int_{(0,\infty)}\eta(t)\,d\mu_{\mathrm{crit}}(t).
\end{align*}
Since $B$ is nondecreasing and locally bounded, this proves
\eqref{eq:bulk-critical-measure-decomposition} and the local
integrability of $J$. At a jump time $t>0$, we have by
\eqref{equ-uleqt} and \eqref{eq:bulk-critical-measure-decomposition}
\begin{equation*}
 \mu_{\mathrm{crit}}(\{t\})=B(t+)-B(t)
 =\int_{E_t^+\setminus E_t}f\,dV.
\end{equation*}

By \eqref{eq:boundary-equals-support} and
\eqref{eq:weak-level-full-variation}, we can apply
\cref{prop:singular-weighted-HK} to $E_t$ for every $t>0$.
The inequality \eqref{eq:singular-weighted-HK} gives $mJ\geq nB$
almost everywhere. This suffices for monotonicity. To characterize equality in~\cref{thm:main-hyperbolic-Minkowski} we shall need the more precise estimate~\eqref{eq:inradius-HK}. It is useful here to replace the inradius by the radius of a sphere of the same area as $\partial E_t$.
Let $R=R(t)$ be determined by
\begin{equation}\label{eq:area-radius}
 A(t)=\omega_m\sinh^m R(t),\qquad t\geq0.
\end{equation}
By \eqref{eq:spherical-arrival}, $B_\rho(z)$ is a positive level
of the flow starting from $B_{\rho/2}(z)$ and hence is outward
minimizing. Thus $B_\rho(z)\subset E_t$ implies
$\omega_m\sinh^m\rho\leq A(t)$. It follows from
\eqref{eq:area-radius} that $r_{\rm in}(E_t)\leq R(t)$.
Increasing the upper limit in \eqref{eq:inradius-HK} to $\tanh R$
and applying \eqref{eq:HK-inner-integral}, we obtain
\begin{equation}\label{eq:weighted-volume-remainder}
 J-\frac nm B\geq\int_{\partial^*E_t}\frac fH
 \left(1-\frac{H\tanh R}{m}\right)_+^n\,d\mu_t
 \qquad\text{for a.e. }t>0.
\end{equation}

We can now combine the estimates for the two integrals. The coefficient of $B$ in the following expression is chosen so that the term $2nB$ in~\eqref{eq:weak-S-growth} cancels when we use the lower bound for the volume derivative.

\begin{proposition}\label[proposition]{prop:weighted-monotonicity}
The function
\begin{equation}\label{eq:volumetric-functional-definition}
 Q(t)=A(t)^{-\alpha}\bigl(S(t)-nmB(t)\bigr)
\end{equation}
is nonincreasing on $[0,\infty)$. More precisely, as measures on
$(0,\infty)$ we have
\begin{equation}\label{eq:weighted-defect}
 -A^\alpha\,dQ\geq nm
 \left(\int_{\partial^*E_t}\frac fH
     \left(1-\frac{H\tanh R}{m}\right)_+^n\,d\mu_t\right)dt
    +nm\,\mu_{\mathrm{crit}}.
\end{equation}
\end{proposition}

\begin{proof}
Applying the product rule for $BV$ functions to
\eqref{eq:volumetric-functional-definition} and using
\eqref{eq:hull-area} and $m\alpha=n-2$, we obtain
\begin{equation}\label{eq:rigidity-defect-measures}
 A^\alpha\,dQ=dS-(\alpha S+2nB)\,dt
   -nm\left(dB-\frac nm B\,dt\right).
\end{equation}
Substituting \eqref{eq:weak-S-growth} and
\eqref{eq:bulk-critical-measure-decomposition} into
\eqref{eq:rigidity-defect-measures} gives
\begin{equation*}
 -A^\alpha\,dQ\geq nm\left(J-\frac nm B\right)dt+nm\,\mu_{\mathrm{crit}}.
\end{equation*}
The estimate \eqref{eq:weighted-defect} now follows from
\eqref{eq:weighted-volume-remainder}. Since $Q$ is left continuous
for $t>0$ and right continuous at zero, $Q$ is nonincreasing on
$[0,\infty)$.
\end{proof}

\subsection{Rigidity on the weak levels}

As we observed in~\cref{rem:HK-offcenter-equality}, equality in~\eqref{eq:inradius-HK} holds for geodesic balls with arbitrary centers. To determine the center as well as the shape of the weak levels, we shall use the value of $Q$ together with the lower bound for $H$ which follows from the vanishing of the remainder in~\eqref{eq:weighted-defect}.

\begin{lemma}\label[lemma]{lem:constant-Minkowski-rigidity}
If $Q(t)=m\omega_m^{1/m}$ for all $t>0$, then $\Omega$ is a
geodesic ball centered at $p$.
\end{lemma}

\begin{proof}
Since $Q$ is constant, the integral in \eqref{eq:weighted-defect}
vanishes for almost every $t>0$. Fix such a time $t$ for which
\eqref{eq:common-good-times} holds. As $f/H>0$ almost everywhere
on $\partial^*E_t$, we have
\begin{equation}\label{eq:rigidity-mean-curvature-bound}
 H\geq m\coth R\qquad\mu_t\text{-a.e.},
\end{equation}
where $R=R(t)$ is given by \eqref{eq:area-radius}. Write
$r=d_{\mathbb H}(p,\cdot)$. Then $f=\cosh r$ and
$\nu(f)\leq|\bar\nabla f|=\sinh r$. By \eqref{eq:area-radius} and
\eqref{eq:volumetric-functional-definition}, the assumption
$Q=m\omega_m^{1/m}$ gives $S-nmB=mA/\sinh R$. Using
\eqref{eq:weighted-flux-integral} and
\eqref{eq:rigidity-mean-curvature-bound}, we obtain
\begin{equation}\label{eq:rigidity-radial-integral}
 \begin{aligned}
 A&=\frac{\sinh R}{m}(S-nmB)
   =\sinh R\int_{\partial^*E_t}\left(\frac{fH}{m}-\nu(f)\right)d\mu_t\\
 &\geq\int_{\partial^*E_t}(\cosh r\cosh R-\sinh r\sinh R)\,d\mu_t
   =\int_{\partial^*E_t}\cosh(r-R)\,d\mu_t\geq A.
 \end{aligned}
\end{equation}
Since $\cosh(r-R)-1$ is continuous and nonnegative,
\eqref{eq:rigidity-radial-integral} implies that $r=R$ on
$\operatorname{spt}\mu_t$. Hence $\partial E_t\subset\partial B_R(p)$
by \eqref{eq:boundary-equals-support}. Each component of
$\mathbb H^n\setminus\partial B_R(p)$ is either contained in $E_t$
or disjoint from $E_t$. As $E_t$ is nonempty, bounded and open,
we conclude that $E_t=B_R(p)$.

Letting $t$ decrease to zero through these times, we have
$\chi_{E_t}\to\chi_{\Omega^+}$ in $L^1(\mathbb H^n)$ by
\eqref{eq:weak-level-one-sided}, \eqref{eq:preliminary-hull-area-law}
and \eqref{eq:weak-spherical-trapping}.
By \eqref{eq:hull-area} and \eqref{eq:area-radius},
$R(t)\to R(0)$. Hence $\Omega^+$ agrees almost everywhere with
$B_{R(0)}(p)$ and \cref{lem:initial-hull-comparison} gives
$\Omega=B_{R(0)}(p)$.
\end{proof}

\begin{proof}[Proof of \cref{thm:main-hyperbolic-Minkowski}]
To apply the two weighted inequalities for smooth hypersurfaces, we need the levels to be star-shaped with respect to the point $p$ which determines the weight $f_p$. Since $p$ need not belong to $\Omega$, we first apply~\cref{thm:main-eventual-smoothness} with center $o\in\Omega$. By
\eqref{eq:weak-spherical-trapping} and
\cref{thm:main-eventual-smoothness}, we can choose $s>T_H$ such that
$p\in E_s$ and $\Sigma_s$ is smooth and strictly star-shaped with
respect to $o$. In particular, $E_s$ has connected exterior.
Since $\{u-s<0\}=E_s$ and \eqref{eq:weak-function-minimization}
is invariant under addition of constants, $u-s$ is a proper weak
solution starting from $E_s$. Applying
\cref{thm:main-eventual-smoothness} with initial domain $E_s$
and center $p$, we see that $\Sigma_t$ is smooth, strictly mean
convex and strictly star-shaped with respect to $p$ for all large
$t$.

Put $c_*=m\omega_m^{1/m}$. For all sufficiently large $t$,
\eqref{eq:weighted-flux-integral} and the inequality of Brendle,
Hung and Wang
\cite[Theorem~1.2]{BrendleHungWang2016} give
\begin{equation}\label{eq:weighted-smooth-bound}
 S(t)-nmB(t)
 =\int_{\Sigma_t}\bigl(fH-m\nu(f)\bigr)\,d\mu_t
 \geq c_*A(t)^\alpha.
\end{equation}
It follows from \eqref{eq:volumetric-functional-definition} and
\eqref{eq:weighted-smooth-bound} that $Q(t)\geq c_*$ for large $t$.
Since $Q$ is nonincreasing by \cref{prop:weighted-monotonicity},
we obtain
\begin{equation}\label{eq:Minkowski-hull-bound}
 S(t)\geq c_*A(t)^\alpha+nmB(t)\qquad\text{for all }t\geq0.
\end{equation}

To prove \eqref{eq:main-hyperbolic-pure-area}, we consider
\begin{equation}\label{eq:pure-area-functional}
 \widehat Q=A^{-\alpha}S-m\omega_m^{-1/m}A^{2/m}.
\end{equation}
By \eqref{eq:hull-area} and \eqref{eq:weak-S-growth} we have
\begin{equation*}
 d\widehat Q
 \leq 2A^{-\alpha}\left(nB-\omega_m^{-1/m}A^{n/m}\right)dt
 =\frac2m(\widehat Q-Q)\,dt.
\end{equation*}
Since $Q\geq c_*$ by \eqref{eq:Minkowski-hull-bound}, it follows that
\begin{equation}\label{eq:pure-area-integrating-factor}
 d\left[e^{-2t/m}(\widehat Q-c_*)\right]
 \leq-\frac2m e^{-2t/m}(Q-c_*)\,dt\leq0.
\end{equation}

We have already seen that for all sufficiently large $T$ the hypersurface $\Sigma_T$ is smooth, strictly mean convex and star-shaped with respect to $p$. The inequality of de Lima and Gir\~ao~\cite[Theorem~1.1]{deLimaGirao2016} therefore gives
\begin{equation*}
 S(T)\geq c_*A(T)^\alpha+m\omega_m^{-1/m}A(T)^{n/m},
\end{equation*}
which is precisely the inequality $\widehat Q(T)\geq c_*$ by~\eqref{eq:pure-area-functional}. To keep track of the equality case we integrate~\eqref{eq:pure-area-integrating-factor} over $[t,T)$ for $0<t<T$. Using the left continuity of $\widehat Q$, we obtain
\begin{equation*}
 e^{-2t/m}(\widehat Q(t)-c_*)\geq e^{-2T/m}(\widehat Q(T)-c_*)
 +\frac2m\int_t^T e^{-2s/m}(Q(s)-c_*)\,ds.
\end{equation*}
Dropping the nonnegative first term on the right and letting $T\to\infty$, we obtain by monotone convergence
\begin{equation}\label{eq:pure-area-integrated}
 e^{-2t/m}(\widehat Q(t)-c_*)\geq
 \frac2m\int_t^\infty e^{-2s/m}(Q(s)-c_*)\,ds\geq0
 \qquad(t\geq0).
\end{equation}
Here the inequality extends to $t=0$ by the right continuity of $\widehat Q$ and monotone convergence as $t\downarrow0$. In particular, using~\eqref{eq:pure-area-functional} at $t=0$ gives
\begin{equation}\label{eq:pure-area-hull-bound}
 S(0)\geq c_*A(0)^\alpha+m\omega_m^{-1/m}A(0)^{n/m}.
\end{equation}

By \eqref{eq:Minkowski-contact-comparison} with $w=f$,
\begin{equation*}
 S(0)\leq\int_{\partial\Omega}fH_+\,d\mu.
\end{equation*}
Since $A(0)=|\partial\Omega^+|$ and $B(0)=\int_{\Omega^+}f\,dV$,
we deduce from \eqref{eq:Minkowski-hull-bound} at $t=0$ and
\eqref{eq:pure-area-hull-bound} the inequalities
\eqref{eq:main-hyperbolic-Minkowski} and
\eqref{eq:main-hyperbolic-pure-area}, respectively.

If equality holds in \eqref{eq:main-hyperbolic-Minkowski}, then
$Q(0)=c_*$. By \cref{prop:weighted-monotonicity} and
\eqref{eq:Minkowski-hull-bound}, $Q(t)=c_*$ for all $t>0$.
If equality holds in \eqref{eq:main-hyperbolic-pure-area}, then
$\widehat Q(0)=c_*$. By \eqref{eq:pure-area-integrated} at $t=0$,
$Q(t)=c_*$ for almost every $t>0$ and hence for every $t>0$ by
left continuity. In either case \cref{lem:constant-Minkowski-rigidity}
implies that $\Omega$ is a geodesic ball centered at $p$.

Conversely, let $\Omega=B_R(p)$. Then $\Omega^+=\Omega$ by
\eqref{eq:preliminary-hull-area-law} and \eqref{eq:spherical-arrival}.
Since $H=m\coth R$ and $f=\cosh R$ on $\partial\Omega$,
substitution of $|\partial\Omega|=\omega_m\sinh^m R$ and
$n\int_\Omega f\,dV=\omega_m\sinh^n R$ gives equality in both
\eqref{eq:main-hyperbolic-Minkowski} and
\eqref{eq:main-hyperbolic-pure-area}.
\end{proof}

\section{The unweighted Minkowski inequality}
\label{sec:unweighted-Minkowski}

Let $\Omega$ be as in \cref{thm:main-unweighted-Minkowski}. We use
the notation of \cref{sec:Minkowski}. Following Brendle, Guan and
Li \cite{BGL} and Pan and Yang \cite{PanYang2025},
we consider
\begin{equation}\label{eq:bgl-functional}
 W(t)=M(t)-m\mathcal V(t),\qquad
 G(t)=A(t)^{-\alpha}\bigl(W(t)-\xi(A(t))\bigr),\qquad t\geq0.
\end{equation}
Since \eqref{eq:bgl-weak-measures} holds as an inequality of measures,
we have
\begin{equation}\label{eq:W-growth}
 dW=dM-m\,d\mathcal V\leq\alpha M\,dt,\qquad
 W(t+)-W(t)=dW(\{t\})\leq0\quad(t>0).
\end{equation}

Let $V_{\mathrm{ball}}(a)$ be the volume of a ball of perimeter $a$.
For $a=\omega_m\sinh^m R$, we have by \eqref{eq:unweighted-sphere-profile}
\begin{equation}\label{eq:bgl-ball-profile}
 V_{\mathrm{ball}}(a)=\omega_m\int_0^R\sinh^m r\,dr,\qquad
 \xi(a)=ma\coth R-mV_{\mathrm{ball}}(a).
\end{equation}
Since $da/dR=ma\coth R$, differentiating
\eqref{eq:bgl-ball-profile} with respect to $R$ gives
\begin{equation}\label{eq:bgl-profile-identity}
 a\xi'(a)=(m-1)a\coth R
 =\alpha\bigl(\xi(a)+mV_{\mathrm{ball}}(a)\bigr).
\end{equation}

\begin{proposition}\label[proposition]{prop:bgl-monotonicity}
The function $G$ is nonincreasing on $[0,\infty)$. In fact,
\begin{equation}\label{eq:bgl-monotonicity-deficit}
 dG\leq -(m-1)A^{-\alpha}
 \bigl(V_{\mathrm{ball}}(A)-\mathcal V\bigr)\,dt\leq0
 \qquad\text{on }(0,\infty).
\end{equation}
\end{proposition}

\begin{proof}
Applying the product rule for $BV$ functions to
\eqref{eq:bgl-functional} and using \eqref{eq:hull-area} and
\eqref{eq:bgl-profile-identity}, we obtain
\begin{align*}
 A^\alpha\,dG
 &=dW-\alpha\bigl(W-\xi(A)\bigr)\,dt-A\xi'(A)\,dt\\
 &=dW-\alpha M\,dt-(m-1)\bigl(V_{\mathrm{ball}}(A)-\mathcal V\bigr)\,dt.
\end{align*}
Now \eqref{eq:bgl-monotonicity-deficit} follows from
\eqref{eq:W-growth} and the hyperbolic isoperimetric inequality
\cite[Theorems~4.25 and~4.39]{Ritore2023}
\begin{equation}\label{eq:bgl-isoperimetric}
 \mathcal V(t)\leq V_{\mathrm{ball}}(A(t)),\qquad t\geq0.
\end{equation}
By \eqref{equ-uleqt}, \eqref{eq:left-H-endpoint},
\eqref{eq:right-H-endpoint} and \eqref{eq:hull-area}, $G$ is left
continuous for $t>0$ and right continuous at zero. Hence $G$ is
nonincreasing on $[0,\infty)$.
\end{proof}

\begin{proof}[Proof of \cref{thm:main-unweighted-Minkowski}]
Fix $o\in\Omega$ and set $r=d_{\mathbb H}(o,\cdot)$.
Let $T_H$ be given by \eqref{eq:explicit-smoothing-time}.
By \cref{thm:main-eventual-smoothness}, $\Sigma_t$ is smooth and
strictly mean convex for $t>T_H$. Since
$\bar\nabla^2r=\coth r\,(\bar g-dr\otimes dr)$, the Gauss formula gives
\begin{equation}\label{eq:bgl-radial-laplacian}
 \Delta_{\Sigma_t}r
 =\bigl(m-1+\langle\nu,\partial_r\rangle^2\bigr)\coth r
 -H\langle\nu,\partial_r\rangle.
\end{equation}
Integrating \eqref{eq:bgl-radial-laplacian} over $\Sigma_t$ and
using $H>0$ and \eqref{eq:quantitative-radial-angle}, we have
\begin{equation}\label{eq:unweighted-mean-curvature-lower}
\begin{aligned}
 M(t)&\geq\int_{\Sigma_t}H\langle\nu,\partial_r\rangle\,d\mu_t
 =\int_{\Sigma_t}\bigl(m-1+\langle\nu,\partial_r\rangle^2\bigr)
       \coth r\,d\mu_t\\
 &\geq\bigl(m-e^{-2(t-T_H)/m}\bigr)A(t).
\end{aligned}
\end{equation}
For $R=R(t)$ given by \eqref{eq:area-radius}, we deduce from
\eqref{eq:bgl-functional}, \eqref{eq:bgl-ball-profile},
\eqref{eq:bgl-isoperimetric} and \eqref{eq:unweighted-mean-curvature-lower}
that
\begin{equation}\label{eq:unweighted-large-time-bound}
\begin{aligned}
 G(t)&\geq A^{-\alpha}(M-mA\coth R)\\
 &\geq -A^{1/m}\bigl(e^{-2(t-T_H)/m}+m(\coth R-1)\bigr)\\
 &=-A(0)^{1/m}e^{(2T_H-t)/m}-m\omega_m^{1/m}e^{-R(t)},
\end{aligned}
\end{equation}
where we have used \eqref{eq:hull-area} and the identity
$A^{1/m}(\coth R-1)=\omega_m^{1/m}e^{-R}$ from \eqref{eq:area-radius}.
Since $R(t)\to\infty$, \eqref{eq:unweighted-large-time-bound} implies
$\liminf_{t\to\infty}G(t)\geq0$.

For $0<s<T$ we integrate \eqref{eq:bgl-monotonicity-deficit}
over $[s,T)$, using the left continuity of $G$.
Letting $T\to\infty$ and then $s\downarrow0$, we obtain by
\eqref{eq:hull-area} and the right continuity of $G$ at zero
\begin{equation}\label{eq:bgl-integrated}
 A(0)^\alpha G(0)\geq(m-1)\int_0^\infty e^{-\alpha t}
 \bigl(V_{\mathrm{ball}}(A(t))-\mathcal V(t)\bigr)\,dt\geq0.
\end{equation}
Taking $w=1$ in \eqref{eq:Minkowski-contact-comparison} and using
\eqref{eq:bgl-functional}, we have
\begin{equation}\label{eq:bgl-initial-comparison}
 \int_{\partial\Omega}H_+\,d\mu-m\operatorname{Vol}(\Omega^+)
 -\xi\bigl(|\partial\Omega^+|\bigr)
 \geq W(0)-\xi(A(0))=A(0)^\alpha G(0).
\end{equation}
The inequality \eqref{eq:main-unweighted-Minkowski} follows from
\eqref{eq:bgl-integrated} and \eqref{eq:bgl-initial-comparison}.

If equality holds in \eqref{eq:main-unweighted-Minkowski}, then
$G(0)\leq0$ by \eqref{eq:bgl-initial-comparison}. Since $m>1$,
the integral in \eqref{eq:bgl-integrated} vanishes. The function
$t\mapsto V_{\mathrm{ball}}(A(t))-\mathcal V(t)$ is nonnegative
by \eqref{eq:bgl-isoperimetric} and right continuous at zero by
\eqref{equ-uleqt} and \eqref{eq:hull-area}. Hence $\operatorname{Vol}(\Omega^+)=V_{\mathrm{ball}}\bigl(P(\Omega^+)\bigr)$.  
Thus $\Omega^+$ agrees almost everywhere with a geodesic ball $B$
by the equality case of \eqref{eq:bgl-isoperimetric}. It follows
from \cref{lem:initial-hull-comparison} that $\Omega=B$.
Conversely, if $\Omega$ is a geodesic ball, then $\Omega^+=\Omega$
by \eqref{eq:preliminary-hull-area-law} and \eqref{eq:spherical-arrival}.
In this case $H>0$ on $\partial\Omega$ and
\eqref{eq:unweighted-sphere-profile} gives equality in
\eqref{eq:main-unweighted-Minkowski}.
\end{proof}

\medskip
\noindent\textbf{Acknowledgements.}
This work was supported by the National Key Research and Development
Program of China (2021YFA1001800), the National Natural Science
Foundation of China (No.~12531002) and the Fundamental Research
Funds for the Central Universities. Rong Zhou was also supported
by the China Postdoctoral Science Foundation (Grant No.~2025M783146).

\medskip
\noindent\textbf{AI Declaration.}
The first version of this paper was completed in August 2026.
In preparing and revising the manuscript, the authors used ChatGPT (5.6 Pro and 6 Astra) to search the literature,
develop proofs, check calculations and improve the exposition.
In particular, ChatGPT assisted with the proof of
\cref{prop:singular-weighted-HK} and the elliptic regularization
argument in \cref{lem:weak-weighted-surface-growth}.
Recently, the authors used 6.2 Astra to simplify
some arguments in the paper. The authors have carefully
reviewed and verified the arguments and calculations and take
full responsibility for the content of the manuscript.


\end{document}